\documentclass{amsart}
\usepackage{amsmath,amssymb}
\usepackage{tikz}
\usepackage{hyperref}
\usepackage{bookmark}
\hypersetup{
 colorlinks=false, pdfborder={0 0 0.85}, pdflinkmargin=0.5pt,
 linkbordercolor={1 0 0}, citebordercolor={0 1 0},
 pdfauthor={Qirui Fang, Yu Teng, Yukun Xiao, Wen Zheng},
 pdftitle={Sub-structure in module categories of affine VOAs of types A, C, B and D}}

\makeatletter
\newcommand{\jumpmark}[1]{\leavevmode\Hy@raisedlink{\hypertarget{#1}{}}}
\newcommand{\sourceref}[2]{\hyper@@link[cite]{}{cite.#1}{#2}}

\newcommand{\markfirstcite}[1]{%
  \ifcsname cited@#1\endcsname\else
    \expandafter\gdef\csname cited@#1\endcsname{}%
    \jumpmark{first.#1}%
  \fi}
\AtBeginDocument{%
  \NewCommandCopy\paper@cite\cite
  \RenewDocumentCommand{\cite}{o m}{%
    \@for\paper@key:=#2\do{\markfirstcite{\paper@key}}%
    \IfNoValueTF{#1}{\paper@cite{#2}}{\paper@cite[#1]{#2}}}%
  \let\paper@bibitem\@bibitem
  \renewcommand{\@bibitem}[1]{%
    \def\@biblabel##1{[\ifcsname cited@#1\endcsname
      \hyper@@link[cite]{}{first.#1}{##1}\else##1\fi]}%
    \paper@bibitem{#1}}}
\makeatother

\def\g{\mathfrak{g}}
\def\Z{\mathbb{Z}}

\def\C{\mathbb{C}}

\numberwithin{equation}{section}
\newtheorem{theo}{Theorem}[section]

\newtheorem{coro}[theo]{Corollary}
\newtheorem{lemm}[theo]{Lemma}
\newtheorem{prop}[theo]{Proposition}

\newtheorem{rema}[theo]{Remark}

\newtheorem{exa}[theo]{Example}

\newcommand{\fin}{\operatorname{fin}}
\newcommand{\zero}{\hat{\mathbf{0}}}
\newcommand{\id}{\operatorname{id}}
\newcommand{\col}{\operatorname{col}}
\newcommand{\Irr}{\operatorname{Irr}}
\newcommand{\Hom}{\operatorname{Hom}}
\newcommand{\Spin}{\operatorname{Spin}}
\newcommand{\htens}{\mathbin{\hat{\otimes}}}
\providecommand{\ydiagram}[1]{\vcenter{\hbox{%
 \begin{tikzpicture}[x=1.12em,y=-1.12em,line width=.42pt]
 \foreach \lengthrow [count=\therow] in {#1}
  {\foreach \boxno in {1,...,\lengthrow}
     {\draw (\boxno,\therow) rectangle ++(1,1);}}
 \end{tikzpicture}}}}

\newcommand{\spincolumn}[2]{\vcenter{\hbox{%
 \begin{tikzpicture}[x=1.02em,y=1.02em,line width=.4pt]
 \fill[black!12] (0,0) rectangle (.5,#1);
 \draw (0,0) rectangle (.5,#1);
 \foreach \j in {1,...,#1}{\draw (0,\j)--(.5,\j);}
 \ifnum#2>0\relax
 \foreach \j in {1,...,#2}{\draw (.5,#1)++(0,-\j) rectangle ++(1,1);}
 \fi
 \end{tikzpicture}}}}

\newcommand{\Usp}{\operatorname{USp}}
\newcommand{\SU}{\operatorname{SU}}
\begin{document}

\title[Sub-structure in module categories of affine VOAs]%
{Sub-structure in module categories of affine VOAs of types $A$, $C$, $B$ and $D$}
\author[Q. Fang, Y. Teng, Y. Xiao, and W. Zheng]{Qirui Fang, Yu Teng, Yukun Xiao, Wen Zheng}

\address{School of Mathematics and Statistics, Qingdao University, Qingdao 266071, China\\
	Qingdao International Mathematics Center, Qingdao, 266071, China}\email{ykxiao@qdu.edu.cn (corresponding author)}

\begin{abstract}
	Let $\g$ be a finite-dimensional simple Lie algebra of
	type $A$, $C$, $B$ or $D$ and $k$ a positive integer.
	We give the prime decomposition of the category
	$\mathcal C_{\widehat{\g},k}$ of ordinary modules for
	the simple affine vertex operator algebra
	$L_{\widehat{\g}}(k,0)$ explicitly and prove that its
	prime factors, regarded as subcategories, are unique up
	to order. Using Young diagrams, we give a uniform
	classification of the premodular and modular subcategories
	of $\mathcal C_{\widehat{\g},k}$.
	For $k\geq3$, the premodular subcategories containing
	at least one simple object which is not a simple current
	are in one-to-one correspondence with the subgroups of
	the center of the corresponding simply connected compact
	Lie group. We determine precisely when this correspondence
	holds at levels one and two.
	For $k\geq2$, the centralizer of the simple currents is
	generated by $\hat{\omega_1}\htens\hat{\omega_1}^{\,*}$,
	where $\hat{\omega_1}$ corresponds to one box.
	For each simple object $\hat{\mu}$ which is not a simple
	current, we determine the least positive integer $m$,
	if it exists, for which this generator is a direct summand
	of $(\hat{\mu}\htens\hat{\mu}^{\,*})^m$.
	For $k\geq3$ this minimum is always $1$ or $2$.	
\end{abstract}

\maketitle

\section{Introduction}\label{sec:intro}

Let $\g$ be a finite-dimensional simple Lie algebra of type $A$,
$C$, $B$ or $D$ and $k$ a positive integer. The ordinary modules
for the simple affine vertex operator algebra $L_{\widehat{\g}}(k,0)$
form a modular tensor category $\mathcal C_{\widehat{\g},k}$
(cf.\ \cite{H1,H2,HL}). We denote by $\hat{\lambda}$ the irreducible
module with top level $L(\lambda)$.
By M\"uger \cite[Theorems~\sourceref{Mu}{4.2} and \sourceref{Mu}{4.5}]{Mu},
every modular tensor category is equivalent to the Deligne product
of any of its modular subcategories and its centralizer. In
particular, it admits a prime decomposition.
M\"uger's examples of quantum doubles of finite abelian groups
\cite[Theorem~\sourceref{Mu}{4.7} and Remark~\sourceref{Mu}{4.8}]{Mu}
show that such a decomposition need not be unique.  It is natural  to ask: when is
$\mathcal C_{\widehat{\g},k}$ prime, and when is its prime
decomposition unique?

We give a uniform treatment of types $A$, $C$, $B$ and $D$.
Using the Young diagram method, we classify the
premodular and modular subcategories of $\mathcal C_{\widehat{\g},k}$.
For every $k\geq1$ we determine the prime factors explicitly and
prove their
uniqueness up to order as subcategories of $\mathcal C_{\widehat{\g},k}$.
In fact, every modular subcategory is the Deligne product of a
unique subset of these factors, and its centralizer is the product
of the remaining factors (Theorem~\ref{summary}~(\ref{part.summary.3})).
Thus each prime modular subcategory is one of these factors and
every prime decomposition contains them all.

Let $\mathcal P$ consist of the premodular subcategories containing
a simple object which is not a simple current. Distinct factors
in a prime decomposition have only the unit object as a common simple object.
Thus, if every member of $\mathcal P$ contains a fixed nontrivial
subcategory, at most one factor can belong to $\mathcal P$.
Let $\mathfrak G$ be the corresponding simply connected compact
Lie group. The action of $Z(\mathfrak G)$ on $L(\lambda)$ gives
the color of both $L(\lambda)$ and $\hat{\lambda}$. In the finite
case the nontrivial semisimple tensor subcategories all contain
the simple modules of color $0$ and correspond to the subgroups
of $Z(\mathfrak G)$ (Section~\ref{sec:finite}). In the affine
case let $\mathcal B_0$ be the subcategory of color $0$ and
$\Phi(\mathcal B)$ the set of colors of the simple objects in
$\mathcal B\in\mathcal P$.
By Lemma~\ref{commonphi}, if $\mathcal B_0\in\mathcal P$ and
$\mathcal B_0\subseteq\mathcal B$ for every $\mathcal B\in\mathcal P$,
then $\Phi$ gives a one-to-one correspondence between $\mathcal P$
and the subgroups of $Z(\mathfrak G)$.

Sawin \cite[Theorem~\sourceref{Sa2}{1}]{Sa2} classified
the closed subsets of the Weyl alcove for quantum groups
at roots of unity, including the exceptional families in
types $B$ and $D$ at level two. His approach uses the
highest long and short roots and the corners of the Weyl
alcove. Our proof is independent of Sawin's classification.
To find objects of color $0$ in $\mathcal B$, we use the idea provided by Xu. We extend his elegant argument for type $A$ \cite[Lemma~\sourceref{Xu1}{2.30}~(\sourceref{Xu1}{1})]{Xu1}
to the other three types. The key observation is that one may use
the one box diagram $\hat{\omega_1}$ even when
$\hat{\omega_1}\notin\mathcal B$.

Let $k\geq2$ and let $\hat{\mu}$ be a simple object of
$\mathcal B\in\mathcal P$ which is not a simple current. In each
type the corresponding Young diagram rule (cf.\ \cite{Cu,CK})
gives at least two distinct simple summands of
$\hat{\omega_1}\htens\hat{\mu}$. By reciprocity,
\[
 2\leq\dim\Hom(\hat{\omega_1}\htens\hat{\mu},
                \hat{\omega_1}\htens\hat{\mu})
 =\dim\Hom(\hat{\omega_1}\htens\hat{\omega_1}^{\,*},
             \hat{\mu}\htens\hat{\mu}^*).
\]
Since the unit object occurs once in each product on the right, they
have another simple summand in common. Thus we find a nontrivial
simple object of color $0$ in $\mathcal B$ without decomposing
$\hat{\mu}\htens\hat{\mu}^*$. 

To prove $\mathcal B_0\subseteq\mathcal B$, it suffices to show
that $\hat{\omega_1}\htens\hat{\omega_1}^{\,*}\in\mathcal B$,
since this object generates $\mathcal B_0$ for $k\geq2$
(Theorem~\ref{summary}~(\ref{part.summary.1})). In types $B$ and $D$
the proof uses the fact that powers of one box give precisely the
diagrams without a half column (Lemma~\ref{BDpower}). In type $A_{r-1}$ the only nontrivial
summand of $\hat{\omega_1}\htens\hat{\omega_1}^{\,*}$ is
$\widehat{\omega_1+\omega_{r-1}}$. In types $C$, $B$ and $D$
the nontrivial summands are the row and the column of two boxes.
The fusion square of either contains the other for $k\geq2$ in
type $C$ and $k\geq3$ in types $B$ and $D$
(Lemmas~\ref{Ctwo} and~\ref{twobox}). Hence for $k\geq3$ every
member of $\mathcal P$ contains $\mathcal B_0$, and since also
$\mathcal B_0\in\mathcal P$, $\Phi$ is bijective in all four types.
At level two in types $B$ and $D$ the row is a simple current. Multiplying two columns shows that
$\Phi$ is bijective in type $B_r$ precisely when $2r+1$ is prime,
and in type $D_r$ precisely when $r=4$ or $r$ is an odd prime.
Both categories are prime at level two in all ranks
(Theorem~\ref{two}).

The simple currents form a group isomorphic to $Z(\mathfrak G)$.
Let $\mathfrak{sc}$ be the subcategory they generate. Computing
their double braiding with the simple objects gives
$\operatorname{Cent}_{\mathcal C_{\widehat{\g},k}}(\mathfrak{sc})
=\mathcal B_0$. Whenever $\Phi$ is bijective, taking centralizers pairs
the pointed subcategories with the members of $\mathcal P$
(Theorem~\ref{summary}~(\ref{part.summary.2})). Since taking centralizers preserves
modularity, it suffices to determine the pointed modular
subcategories in these cases.

In type $A_{r-1}$ each prime $q$ dividing $r$ but not $k$ gives
a pointed prime factor $\langle\hat{k\omega_{r/q^a}}\rangle$,
where $q^a$ is the highest power of $q$ dividing $r$. At level one
these are all the prime factors. For $k\geq2$ their common
centralizer is the remaining prime factor. In type $C_r$ the
simple current $\hat{k\omega_r}$ has order two and conformal
weight $rk/4$. By \eqref{balall} its double braiding with itself
acts as $(-1)^{rk}$. For odd $rk$ we obtain
\[
 \mathcal C_{\hat C_r^{(1)},k}\cong
 \langle\hat{\omega_2}\rangle\boxtimes\langle\hat{k\omega_r}\rangle.
\]
For even $rk$ the category is prime (Theorems~\ref{Cthm} and~\ref{one}).
In type $B_r$ the category is always prime. In type $D_r$ it is
prime at every even level. At odd level $\mathfrak{sc}$ is modular
and splits into the two prime factors
$\langle\hat{k\omega_{r-1}}\rangle$ and $\langle\hat{k\omega_r}\rangle$
precisely when $r\equiv2\pmod4$. For odd $k\geq3$ its centralizer
$\langle\hat{\omega_2}\rangle$ is the remaining prime factor.

We return to the one box argument to study fusion powers.
For instance, in type $C_r$ with $k\geq2$, both
$\hat{\omega_1}^{\,2}$ and $\hat{\omega_r}^{\,2}$ generate
$\mathcal B_0$, but $\hat{\omega_1}^{\,2}$ first occurs in
$(\hat{\omega_r}^{\,2})^m$ when $m=2$. Such a least exponent
is not specified by the classification of closed subsets
\cite[Theorem~\sourceref{Sa2}{1}]{Sa2}. For $k\geq2$ and each
simple object $\hat{\mu}$ which is not a simple current, we determine
\[
 m_{\hat{\mu}}=\min\{m\in\Z_{>0}\mid
 \hat{\omega_1}\htens\hat{\omega_1}^{\,*}
       <(\hat{\mu}\htens\hat{\mu}^{\,*})^m\},
 \qquad \min\emptyset=\infty.
\]
Here $X<Y$ means that $X$ is a direct summand of $Y$. In type $A$
we have $m_{\hat{\mu}}=1$ by
\cite[Lemma~\sourceref{Xu1}{2.30}~(\sourceref{Xu1}{1})]{Xu1}.
For $k\geq2$ in type $C$ and $k\geq3$ in types $B$ and $D$,
$m_{\hat{\mu}}=2$ if $\hat{\omega_1}\htens\hat{\mu}$ has exactly
two simple summands and $m_{\hat{\mu}}=1$ otherwise
(Theorem~\ref{boxpower}).
At level two in types $B_r$ and $D_r$, $m_{\hat{\mu}}=2$ for a
diagram with a half column. For a column of height $j$ it is the
least $t>0$ with $tj\equiv\pm1$ modulo $2r+1$ or $r$, respectively,
if such a $t$ exists. A common exponent exists precisely when
$2r+1$ is prime in type $B_r$ or $r$ is an odd prime in type $D_r$.
Its least value is $r$ or $(r-1)/2$, respectively. In type $D_4$
at level two, $\Phi$ is bijective although
$m_{\hat{\omega_2}}=\infty$. Indeed, $\hat{\omega_2}$ generates
$\mathcal B_0$ and occurs in $\hat{\omega_1}^{\,2}$, whereas every
power of $\hat{\omega_2}^{\,2}$ is a direct sum of simple currents.

\textbf{Convention.}
We use $A_{r-1}$ $(r\geq2)$, $C_r$ $(r\geq2)$, $B_r$ $(r\geq2)$
and $D_r$ $(r\geq4)$. In counting subcategories in the affine case
we mean proper nontrivial ones. In stating correspondences with
\emph{all} subgroups we include the extreme cases whenever applicable.
In particular $\mathcal P$ contains $\mathcal C_{\widehat{\g},k}$
when $\mathcal C_{\widehat{\g},k}$ is not pointed.

This paper is organized as follows. Section~\ref{sec:prelim}
recalls basic facts on fusion rules and simple currents. In
Section~\ref{sec:finite} we treat the finite case. In
Section~\ref{sec:affine} we classify the premodular subcategories
and give the prime decompositions in the affine case.
Section~\ref{sec:end} summarizes the results and gives the counting
formulas and the least exponents in Theorem~\ref{boxpower}.

\section{Preliminaries}\label{sec:prelim}

We assume that the reader is familiar with the notion of a vertex
operator algebra (VOA) and its basic properties as in \cite{FHL,FLM,LL1},
and with the basic facts on modular tensor categories as in \cite{EGNO,HK}.

\subsection{Affine vertex operator algebra}\label{sec:voa}

Let $l$ be the rank of $\g$, $\mathfrak h$ a Cartan subalgebra of $\mathfrak g$,
$\Delta$ the corresponding root system and $Q$ the root lattice.
Let $\langle\cdot,\cdot\rangle$ be the invariant symmetric
non-degenerate bilinear form on $\g$ such that
$\langle\alpha,\alpha\rangle=2$ for any long root $\alpha$.
We identify $\mathfrak h$ with $\mathfrak h^*$ via this form.
Fix a set of simple roots $\alpha_1,\ldots,\alpha_l$.
Denote the corresponding fundamental weights by
$\omega_1,\ldots,\omega_l$ and the highest root by
$\theta=\sum_{i=1}^l a_i\alpha_i$. Let
\[
 P=\bigoplus_{i=1}^l\Z\omega_i,\qquad
 P_+=\bigoplus_{i=1}^l\Z_{\geq 0}\omega_i,\qquad
 P_+^k=\{\lambda\in P_+\mid \langle\lambda,\theta\rangle\leq k\}.
\]

For $\lambda\in P_+$ let $L(\lambda)$ be the irreducible $\g$-module
of highest weight $\lambda$. The irreducible ordinary $L_{\widehat{\g}}(k,0)$-modules
are precisely the integrable highest weight modules
$L_{\widehat{\g}}(k,\lambda)=L_{\widehat{\g}}(k,L(\lambda))$,
$\lambda\in P_+^k$ \cite{FrenkelZhu1992},
\cite[Theorem~\sourceref{HL}{1.3}]{HL}. By complete reducibility
\cite[Proposition~\sourceref{LiAff}{2.2}]{LiAff}, as a $\C$-linear
category $\mathcal C_{\widehat{\g},k}$ consists of finite direct
sums of these $\widehat{\g}$-modules, since $P_+^k$ is finite and
each top level has finite multiplicity. The homomorphisms coincide since $L_{\widehat{\g}}(k,0)$ is generated by $a(-1)\mathbf1$, $a\in\g$.

The degree derivation acts as $-L(0)$. We write
\[
 \hat{\lambda}=(\lambda,k,-h_{\hat{\lambda}}),\qquad
 h_{\hat{\lambda}}=\frac{\langle\lambda,\lambda+2\rho\rangle}
                          {2(k+h^\vee)},
\]
where $h_{\hat{\lambda}}$ is the conformal weight,
$\rho=\sum_{i=1}^l\omega_i$ and $h^\vee$ is the dual Coxeter number.
We also use $\lambda$ and $\hat{\lambda}$ for the corresponding
irreducible modules, in particular $\mathbf 0$ for the trivial
$\g$-module and $\zero$ for the unit object $L_{\widehat{\g}}(k,0)$.

For the fusion product \cite[Theorem~\sourceref{HL}{3.13}]{HL} we write
\[
 \hat{\lambda}\boxtimes\hat{\mu}
  =\bigoplus_{\nu\in P_+^k}N_{\hat{\lambda},\hat{\mu}}^{\hat{\nu}}
                       \hat{\nu}.
\]
For the fusion rules see \cite{H1} and
\cite[Section~\sourceref{Gan}{2.1}]{Gan}.
We also write $\hat{\lambda}\htens\hat{\mu}$ or simply
$\hat{\lambda}\hat{\mu}$ for the above fusion product. We write
$X<Y$ if $X$ is a direct summand of $Y$ and
$(X,Y)=\dim\Hom(X,Y)$. For two categories $\mathcal B_1$ and
$\mathcal B_2$, $\mathcal B_1\boxtimes\mathcal B_2$ denotes their
Deligne product.

Let $\mathcal C$ be a modular tensor category.
A premodular subcategory $\mathcal B$ of $\mathcal C$ is a full
subcategory closed under isomorphisms, finite direct sums, direct
summands, tensor products and duals, containing the unit object and
having the induced braiding and twist. Denote the set of isomorphism
classes of simple objects of $\mathcal B$ by $\Irr\mathcal B$ and
the subcategory generated by $X_1,\ldots,X_s$ by
$\langle X_1,\ldots,X_s\rangle$. A simple object $X$ is a simple current
if $X\otimes X^*$ is the unit object. A subcategory is pointed if
all its simple objects are simple currents.

Let $\beta$ be the braiding of $\mathcal C$. We denote the
centralizer of $\mathcal B$ in $\mathcal C$ by
\[
 \operatorname{Cent}_{\mathcal C}(\mathcal B)
 =\{X\in\mathcal C\mid
 \beta_{Y,X}\circ\beta_{X,Y}=\id_{X\otimes Y}
 \text{ for any }Y\in\mathcal B\}.
\]
The M\"uger center of $\mathcal B$ is
$\mathcal Z_2(\mathcal B)=\mathcal B\cap\operatorname{Cent}_{\mathcal C}(\mathcal B)$.
By \cite{Mu}, if $\mathcal C$ is modular, then
$\operatorname{Cent}_{\mathcal C}(\operatorname{Cent}_{\mathcal C}(\mathcal B))=\mathcal B$.
Moreover, $\mathcal B$ is modular if and only if
$\operatorname{Cent}_{\mathcal C}(\mathcal B)$ is modular. In this case
$\mathcal C\cong\mathcal B\boxtimes\operatorname{Cent}_{\mathcal C}(\mathcal B)$.
A nontrivial modular tensor category is said to be prime if it has
no proper nontrivial modular subcategory. We also use sub-MTC for
a modular tensor subcategory.

For $\lambda\in P_+$ we call $\langle\lambda,\theta\rangle$ the
level of $\lambda$. We recall two facts about fusion multiplicities.
For (\ref{part.color.1}), see the inequality following
(\sourceref{UW}{8}) in \cite{UW}.
For (\ref{part.color.2}), since $\nu<\lambda\otimes\mu$ implies
$\langle\nu,\theta\rangle\leq\langle\lambda+\mu,\theta\rangle$,
we need only omit the summands of level $k+1$ by the fusion
modification rules of Cummins and King \cite{Cu,CK}.

\begin{lemm}\label{color}
Let $\lambda,\mu,\nu\in P_+^k$.
\begin{enumerate}
\item\label{part.color.1} We have
\[
 N_{\hat{\lambda},\hat{\mu}}^{\hat{\nu}}
 \leq (\nu,\lambda\otimes\mu).
\]
In particular,
\[
 \hat{\nu}<\hat{\lambda}\htens\hat{\mu}
 \quad\Longrightarrow\quad
 \lambda+\mu-\nu\in Q.
\]

\item\label{part.color.2} If $\langle\lambda+\mu,\theta\rangle\leq k+1$, then
\[
 N_{\hat{\lambda},\hat{\mu}}^{\hat{\nu}}
 =(\nu,\lambda\otimes\mu).
\]
In particular, this holds if $\langle\mu,\theta\rangle=1$.
\end{enumerate}
\end{lemm}

We record the condition $\lambda\in P_+^k$ in terms of the Young
diagram of $\lambda$. Let $l_i$ be the length of its $i$th row,
counting a half box as $\frac12$. For
$\lambda=\sum_{i=1}^l\lambda_i\omega_i\in P_+$ we have
\[
 \langle\lambda,\theta\rangle
 =\frac12\sum_{i=1}^l a_i\lambda_i\langle\alpha_i,\alpha_i\rangle.
\]
Using the formulas for the row lengths in Section~\ref{sec:affine}, we obtain
the following table.
\[
 \begin{array}{l|c|c}
 \text{Type and diagram}&\text{Level }\langle\lambda,\theta\rangle
       &\text{Integrability at level } k\\ \hline
 A_{r-1}\ (l_r=0)&l_1&l_1\leq k\\
 C_r&l_1&l_1\leq k\\
 B_r,\ D_r\ \text{without a half column}&l_1+l_2&l_1+l_2\leq k\\
 B_r,\ D_r\ \text{with a half column}&l_1+l_2&
     \lfloor l_1\rfloor+\lfloor l_2\rfloor+1\leq k
 \end{array}
\]
In the last row $\lfloor l_i\rfloor$ is the number of full boxes
in row $i$. The half column contributes $\frac12$ to each of the
first two rows and hence one to the level.

Thus the last assertion of Lemma~\ref{color} applies to every
fundamental weight in types $A$ and $C$, and to one box and
each half column in types $B$ and $D$.

\subsection{Simple currents and the double braiding}\label{sec:currents}

As usual, $\omega_0=0$. Recall that $\hat{k\omega_i}$ is a simple
current if the coefficient $a_i$ of $\alpha_i$ in the highest
root $\theta$ is one \cite{Li}. Thus, in addition to $\zero$, we
have the following simple currents (cf.\ \cite{Gan}).
\[
 \begin{array}{c|cccc}
 \g&A_{r-1}&C_r&B_r&D_r\\ \hline
 i&1,\ldots,r-1&r&1&1,r-1,r
 \end{array}
\]
We will see by the one box calculation that these are all the
simple currents. We use $\hat{\lambda}^*=\hat{\lambda^*}$, since
the top level of the contragredient module is the dual of $L(\lambda)$
\cite{FHL}.

For a simple current $J$ and a simple object $X$, $J\htens X$ is
simple. The twist of a simple object $X$ is
$e^{2\pi\mathrm i h_X}\id_X$. Thus the balance equation gives
(cf.\ the formula preceding Lemma~\sourceref{FTXZ}{3.1} in \cite{FTXZ})
\begin{equation}\label{balall}
 \beta_{X,J}\circ\beta_{J,X}
 =\exp[-2\pi\mathrm i(h_J+h_X-h_{J\htens X})]\cdot\id_{J\htens X}.
\end{equation}

\begin{lemm}\label{scalar}
Let $X,Y,Z\in\mathcal C$. If the double braidings of $X$ with $Y$ and $Z$ act
by the scalars $\xi$ and $\eta$, respectively, then
\[
 \beta_{W,X}\circ\beta_{X,W}
 =\xi\eta\,\id_{XW},\qquad W<Y\htens Z.
\]
\end{lemm}
\begin{proof}
By the hexagon axiom,
\[
 \begin{aligned}
 \beta_{YZ,X}\circ\beta_{X,YZ}
 &=\eta\big((\beta_{Y,X}\circ\beta_{X,Y})\otimes\id_Z\big)\\
 &=\xi\eta\,\id_{XYZ}.
 \end{aligned}
\]
The assertion follows by naturality.
\end{proof}
Interchanging the two objects leaves the scalar unchanged, since
the two double braidings are conjugate. Suppose the scalar for a
simple current $J$ and a simple object $X$ is $\xi$. For $J$ and
$X^m$ it is $\xi^m$ by induction. For $J$ and $X^*$ it is
$\xi^{-1}$ since $\zero<X\htens X^*$.

\section{Finite case}\label{sec:finite}
Denote by $\mathcal C_{\g}^{\fin}$ the category of finite-dimensional
$\g$-modules. We consider full tensor subcategories containing the
unit object and closed under isomorphisms, finite direct sums,
direct summands and duals.
Let $\mathfrak G$ be the simply connected compact Lie group
whose Lie algebra has complexification $\g$. Since $\mathfrak G$
is simply connected, every finite-dimensional $\g$-module integrates
uniquely to a $\mathfrak G$-module. We use the same notation for
both modules. For $\lambda=\sum_{i=1}^l\lambda_i\omega_i\in P_+$,
the color $\col(\lambda)$ can be defined in two equivalent ways.
\begin{enumerate}
\item\label{part.coldef.1} Suppose that $Z(\mathfrak G)$ is cyclic of order $n$.
If a fixed generator $c$ acts on $\lambda$ as
$\exp(2\pi\mathrm i\,m/n)$, we define $\col(\lambda)=m\pmod n$.
If $Z(\mathfrak G)\cong\Z_2\times\Z_2$, we take two independent
generators and define the two components of $\col(\lambda)$
in the same way.

\item\label{part.coldef.2} If $Z(\mathfrak G)$ is cyclic of order $n$,
let $v=(v_1,\ldots,v_l)$ be the congruence vector in the following
table. We define
\[
             \col(\lambda)\equiv\sum_{i=1}^l v_i\lambda_i\pmod n.
\]
For $D_r$ with $r$ even, we use the two congruence vectors
in the indicated order, each modulo $2$.
\end{enumerate}
Here $\Usp(2r)$ denotes the compact symplectic group on $\C^{2r}$.

\begin{center}
\begin{tabular}{|c|c|c|c|}
\hline
$\mathfrak g$&$\mathfrak G$&$Z(\mathfrak G)$&$v$\\ \hline
$A_{r-1}$&$\SU(r)$&$\Z_r$&$(1,2,\ldots,r-1)$\\ \hline
$C_r$&$\Usp(2r)$&$\Z_2$&$(1,2,\ldots,r)$\\ \hline
$B_r$&$\Spin(2r+1)$&$\Z_2$&$(0,\ldots,0,1)$\\ \hline
$D_r$, $r$ odd&$\Spin(2r)$&$\Z_4$&$(2,4,\ldots,2r-4,r-2,r)$\\ \hline
$D_r$, $r$ even&$\Spin(2r)$&$\Z_2\times\Z_2$&
 $\begin{array}{c}
 (1,0,\ldots,1,0,1,0)\\
 (1,0,\ldots,1,0,0,1)
 \end{array}$\\ \hline
\end{tabular}
\end{center}

For later use we write out the last three rows of the table.
\begin{equation}\label{colors}
 \begin{aligned}
 B_r:\quad &\col(\lambda)\equiv\lambda_r\pmod2,\\
 D_r\ (r\ {\rm odd}):\quad
 &\col(\lambda)\equiv 2\sum_{i=1}^{r-2}i\lambda_i
                +(r-2)\lambda_{r-1}+r\lambda_r\pmod4,\\
 D_r\ (r\ {\rm even}):\quad
 &\col(\lambda)\equiv
 \left(\sum_{i=1}^{r-2}i\lambda_i+\lambda_{r-1},
       \sum_{i=1}^{r-2}i\lambda_i+\lambda_r\right)\pmod2.
 \end{aligned}
\end{equation}
Since $P/Q$ is naturally isomorphic to the character group
of $Z(\mathfrak G)$ (see \cite{DMS}), the two definitions agree for a suitable
choice of generators of $Z(\mathfrak G)$. In particular,
\[
\col(\lambda)=\col(\mu)
\quad\Longleftrightarrow\quad
\lambda-\mu\in Q.
\]
We denote the trivial subgroup by $0$.

For a semisimple tensor subcategory $\mathcal B$ of
$\mathcal C_{\g}^{\fin}$, define
\[
 \Phi(\mathcal B)=\{\col(\lambda)\mid\lambda\in\Irr\mathcal B\}.
\]
Clearly $\Phi(\mathcal B)$ is a subgroup of $Z(\mathfrak G)$,
since $\col(\mathbf 0)=0$, $\col(\lambda^*)=-\col(\lambda)$ and
$\col(\nu)=\col(\lambda)+\col(\mu)$ for any $\nu<\lambda\otimes\mu$.

\jumpmark{duality}In type $A$ the Dynkin labels of $\lambda^*$ are those of
$\lambda$ in reverse order. All irreducible modules are self-dual
in types $C$ and $B$, and in type $D$ of even rank. In type $D$
of odd rank duality interchanges $\lambda_{r-1}$ and $\lambda_r$ (cf.\ \cite{DMS}).

Let $v_0$ be the highest weight of the adjoint representation. Thus
\[
 \begin{array}{c|cccc}
 \g & A_{r-1} & C_r & B_2 & B_r\ (r\geq3),\ D_r \\ \hline
 v_0 & \omega_1+\omega_{r-1} & 2\omega_1 & 2\omega_2 & \omega_2
 \end{array}
\]
In types $B$ and $D$, $v_0$ is a faithful self-dual module for
$\operatorname{SO}(2r+1)$ and $\operatorname{PSO}(2r)$, respectively.
Both groups are compact and connected.

If $U$ is a faithful finite-dimensional module for a compact connected
semisimple Lie group, then every irreducible module occurs in some
tensor power of $U$ (cf.\ \cite[Chapter~\sourceref{BD}{III}]{BD}).

Denote by $\mathcal B_0$ the subcategory generated by all irreducible
modules of color $0$.

\begin{lemm}\label{finzero}
If $\mathcal B$ is a nontrivial semisimple tensor subcategory of
$\mathcal C^{\fin}_{\g}$, then
\[
 \mathcal B_0=\langle\omega_1\otimes\omega_1^*\rangle
             =\langle v_0\rangle\subseteq\mathcal B.
\]
In particular, if $\Phi(\mathcal B)=0$, then $\mathcal B=\langle v_0\rangle$.
\end{lemm}
\begin{proof}
Choose a nontrivial irreducible $\mu\in\mathcal B$. Since $\g$ is
simple, its action on $\mu$ embeds the adjoint module in
$\operatorname{End}L(\mu)$. Thus $v_0<\mu\otimes\mu^*$ and
$\langle v_0\rangle\subseteq\mathcal B$.

\emph{Step 1.} Let $\lambda$ be an irreducible module of color
$0$. We claim that for some
$m\in\Z_{\geq0}$,
\[
             \lambda<\omega_1^m,\qquad \mathbf0<\omega_1^m.
\]
In types $A$ and $C$, $\omega_1$ is a faithful module for
$\SU(r)$ and $\Usp(2r)$, respectively. Since both groups are compact
and simply connected, $\lambda<\omega_1^s$ for some $s\geq0$.

In types $B$ and $D$, let $N=2r+1$ and $2r$, respectively.
For the simply connected compact group $\Spin(N)$, $\omega_r$ is
faithful in type $B$ and in type $D$ of odd rank, and
$\omega_{r-1}\oplus\omega_r$ is faithful in type $D$ of even rank.
Indeed, an element acting trivially also fixes $\g$ in the endomorphism
algebra and hence is central. The assertion follows from \eqref{colors}.

Taking colors in the tensor powers of these faithful modules gives, for
some $a,b\in\Z_{\geq0}$,
\[
 \lambda<
 \begin{cases}
 \omega_r^{2a}, & B_r,\\
 \omega_r^{4a}, & D_r,\ r\ {\rm odd},\\
 \omega_{r-1}^{2a}\otimes\omega_r^{2b}, & D_r,\ r\ {\rm even}.
 \end{cases}
\]
Indeed, $\col(\omega_r)$ has order two in type $B$ and order four
in type $D$ of odd rank. In the last case the two half-spin modules
have independent colors of order two. Hence in the expansion of a
power of $\omega_{r-1}\oplus\omega_r$, a term containing $\lambda$
must have both exponents even. As $-1\in\Spin(N)$ acts as $-1$ on
each spin module, these products descend to $\operatorname{SO}(N)$.
Since $\omega_1$ is a
faithful module for the compact connected group $\operatorname{SO}(N)$,
again $\lambda<\omega_1^s$ for some $s\geq0$.

In all four types we may take $s$ to be the number of boxes in the
Young diagram of $\lambda$. Indeed, $\lambda_r$ in type $B$ and
$\lambda_{r-1}+\lambda_r$ in type $D$ are even by \eqref{colors},
so the diagram has no half column. By the Pieri rule
\cite[Corollary~\sourceref{Ok}{3.6}]{Ok}, we obtain $\lambda$ by
adding one box at a time. In type $D$ we choose the
required sign when the $r$th row first appears.

In type $A_{r-1}$, $r\mid s$ and
$\mathbf{0}<\omega_1^r$ since the determinant
representation of $\mathrm{SU}(r)$ is trivial. In types $C$, $B$ and $D$, $\omega_1$ is self-dual,
so $\mathbf0<\omega_1^2$. In types $C$ and $D$, $s$ is even since
$\col(\omega_1)$ has order two. Thus $m=s$ works except possibly
in type $B_r$ when $s$ is odd. In this case the determinant gives
$\mathbf0<\omega_1^{2r+1}$, so
\[
 \lambda=\lambda\otimes\mathbf0<\omega_1^{s+2r+1},
 \qquad \mathbf0<(\omega_1^2)^{(s+2r+1)/2}.
\]
Thus $m=s+2r+1$ has the required property. In all four cases we obtain
\[
 \lambda=\lambda\otimes\mathbf0^*
    <\omega_1^m\otimes(\omega_1^*)^m
    \cong(\omega_1\otimes\omega_1^*)^m.
\]
As $\omega_1\otimes\omega_1^*$ has color $0$, this proves
$\mathcal B_0=\langle\omega_1\otimes\omega_1^*\rangle$.

\emph{Step 2.} By the finite tensor product rules,
\[
 \omega_1\otimes\omega_1^*=
 \begin{cases}
 \mathbf0\oplus v_0,& A_{r-1},\\
 \mathbf0\oplus v_0\oplus\omega_2,& C_r,\\
 \mathbf0\oplus v_0\oplus2\omega_1,& B_r,\ D_r.
 \end{cases}
\]
To obtain the extra summand in $v_0^2$ we first delete a box
and then add one in type $C$, and reverse the order in types
$B$ and $D$ (cf.\ \cite[Theorems~\sourceref{Ok}{3.2} and \sourceref{Ok}{4.1}]{Ok}).
\[
 \begin{aligned}
 &C_r &&\ydiagram{2}\xrightarrow{\ -1\ }\ydiagram{1}
                 \xrightarrow{\ +1\ }\ydiagram{1,1}
       &&\omega_2<(2\omega_1)^2=v_0^2,\\
 &B_r,\ D_r &&\ydiagram{1,1}\xrightarrow{\ +1\ }\ydiagram{2,1}
                 \xrightarrow{\ -1\ }\ydiagram{2}
       &&2\omega_1<v_0^2.
 \end{aligned}
\]
Here the two-box column represents $2\omega_2$ in type $B_2$.
Hence $\omega_1\otimes\omega_1^*\in\langle v_0\rangle$. Since
$v_0<\omega_1\otimes\omega_1^*$, we have
$\mathcal B_0=\langle v_0\rangle$. This proves the lemma.
\end{proof}

\begin{prop}\label{finPhi}
$\Phi$ is one-to-one and onto from the set of nontrivial semisimple
tensor subcategories of $\mathcal C^{\fin}_{\g}$ to the set of
subgroups of $Z(\mathfrak G)$.
\end{prop}
\begin{proof}

If $\Phi(\mathcal B_1)=\Phi(\mathcal B_2)$, then for any irreducible
$\lambda_1\in\mathcal B_1$, there exists an irreducible
$\lambda_2\in\mathcal B_2$ such that
$\col(\lambda_1)=\col(\lambda_2)$. Thus all the direct summands of
$\lambda_1\lambda_2^*$ have color $0$. By Lemma~\ref{finzero},
\[
 \lambda_1\lambda_2^*\in\mathcal B_0\subseteq\mathcal B_2,\qquad
 \lambda_1<\lambda_1\lambda_2^*\lambda_2\in\mathcal B_2.
\]
Hence $\mathcal B_1\subseteq\mathcal B_2$. Similarly,
$\mathcal B_2\subseteq\mathcal B_1$. This proves injection.

As for surjection, let $H$ be a subgroup of $Z(\mathfrak G)$. Then
$\langle\lambda\mid\col(\lambda)\in H\rangle$ contains $\mathcal B_0$
and has color group $H$, since every color occurs. Indeed, we can take
$\mathbf0,\omega_1,\ldots,\omega_{r-1}$ in type $A$,
$\mathbf0,\omega_1$ in type $C$, $\mathbf0,\omega_r$ in type $B$ and
$\mathbf0,\omega_1,\omega_{r-1},\omega_r$ in type $D$.
\end{proof}

In particular, for type $A_{r-1}$ we have
$\langle\omega_i\rangle\mapsto\langle i\rangle$ for $1\leq i<r$, and
$\langle v_0\rangle\mapsto 0$. For types $C$ and $B$ there are just two
possibilities, $\langle v_0\rangle$ and $\mathcal C_{\g}^{\fin}$.
For type $D$ of odd rank $\langle\omega_1\rangle=\langle\omega_r^2\rangle$ has color group
$\langle2\rangle\subseteq\Z_4$, and $\langle\omega_r\rangle=\langle\omega_{r-1}\rangle
=\mathcal C_{\g}^{\fin}$. For type $D$ of even rank the three
subgroups of order two are obtained as follows.
\[
 \langle\omega_1\rangle\mapsto\langle(1,1)\rangle,\quad
 \langle\omega_{r-1}\rangle\mapsto\langle(1,0)\rangle,\quad
 \langle\omega_r\rangle\mapsto\langle(0,1)\rangle.
\]
Thus the numbers of nontrivial semisimple tensor subcategories,
including the whole category, are $d(r),2,2,3,5$ for $A_{r-1}$,
$C_r$, $B_r$, $D_r$ with $r$ odd and $D_r$ with $r$ even,
respectively. Here $d(r)$ denotes the number of positive divisors
of $r$.

\section{Affine case}\label{sec:affine}

Let $k$ be a positive integer. For $\lambda\in P_+^k$ we write
$\phi(\hat{\lambda})=\col(\lambda)$. Denote by $\mathfrak{sc}$
the premodular subcategory generated by all the simple currents.
Let
\[
 \begin{aligned}
 \mathcal P&=\left\{\begin{array}{c|l}
  \mathcal B\subseteq\mathcal C_{\widehat{\g},k}&
       \mathcal B\text{ is a premodular subcategory containing}\\
       &\text{at least one simple object which is not a simple current}
 \end{array}\right\},\\
 \mathcal G&=\{\text{Subgroups of }Z(\mathfrak G)\}.
 \end{aligned}
\]
As in the finite case, define
\[
 \begin{array}{rcl}
 \Phi:\mathcal P&\longrightarrow&\mathcal G\\
 \mathcal B&\longmapsto&
 \Phi(\mathcal B)=\{\phi(\hat{\lambda})\mid
                   \hat{\lambda}\in\Irr\mathcal B\}.
 \end{array}
\]
We use $\Phi(\mathcal B)$ for any premodular subcategory $\mathcal B$.
By Lemma~\ref{color}~(\ref{part.color.1}) this is a subgroup. Every color occurs,
since the representatives in the proof of Proposition~\ref{finPhi}
have level at most one. Let
$\mathcal B_0=\langle\hat{\lambda}\mid\phi(\hat{\lambda})=0\rangle$.

\begin{lemm}\label{commonphi}
\begin{enumerate}
\item\label{part.commonphi.1} If $\mathcal B$ is a premodular subcategory
of $\mathcal C_{\widehat{\g},k}$ containing $\mathcal B_0$, then
\[
 \mathcal B=\langle\hat{\lambda}\mid
                 \phi(\hat{\lambda})\in\Phi(\mathcal B)\rangle.
\]

\item\label{part.commonphi.2} If $\mathcal B_0\in\mathcal P$ and
every member of $\mathcal P$ contains $\mathcal B_0$, then
$\Phi:\mathcal P\longrightarrow\mathcal G$ is one-to-one and onto.
Its inverse sends $H$ to
$\langle\hat{\lambda}\mid\phi(\hat{\lambda})\in H\rangle$.
\end{enumerate}
\end{lemm}
\begin{proof}
(\ref{part.commonphi.1}) If $\phi(\hat{\lambda})\in\Phi(\mathcal B)$,
choose $\hat{\mu}\in\Irr\mathcal B$ of the same color as
$\hat{\lambda}$. By Lemma~\ref{color}~(\ref{part.color.1}), every
simple summand of $\hat{\lambda}\hat{\mu}^*$ has color $0$. Thus
$\hat{\lambda}\hat{\mu}^*\in\mathcal B_0\subseteq\mathcal B$ and
$\hat{\lambda}<\hat{\lambda}\hat{\mu}^*\hat{\mu}\in\mathcal B$.
The reverse inclusion is clear.

(\ref{part.commonphi.2}) If $\Phi(\mathcal B_1)=\Phi(\mathcal B_2)$
for $\mathcal B_1,\mathcal B_2\in\mathcal P$, then
$\mathcal B_1=\mathcal B_2$ by (\ref{part.commonphi.1}).
For $H\in\mathcal G$, let $\mathcal B$ be the subcategory generated
by the simple objects with colors in $H$. Since $0\in H$, we have
$\mathcal B_0\subseteq\mathcal B$. Thus $\mathcal B\in\mathcal P$
as $\mathcal B_0\in\mathcal P$. By Lemma~\ref{color}~(\ref{part.color.1}),
the duals and the simple summands of fusion products of these
objects still have colors in $H$. Since every color occurs,
$\Phi(\mathcal B)=H$.
\end{proof}

To find a nontrivial object of color $0$ in $\mathcal B$, let
$\hat{\mu}\in\mathcal B$ be simple. By rigidity,
\begin{equation}\label{hom}
 (\hat{\omega_1}\hat{\mu},\hat{\omega_1}\hat{\mu})
     =(\hat{\omega_1}\hat{\omega_1}^{\,*},\hat{\mu}\hat{\mu}^*).
\end{equation}
If the left hand side is at least two, the two products on the
right have a common simple summand other than $\zero$, since
$\zero$ occurs once in each.

Finally, if $\operatorname{Cent}_{\mathcal C}(\mathfrak{sc})=\mathcal B_0$,
the double centralizer theorem \cite{Mu} gives the order-reversing correspondence
\begin{equation}\label{correspondence}
 \mathcal D\subseteq\mathfrak{sc}
 \quad\longleftrightarrow\quad
 \mathcal B=\operatorname{Cent}_{\mathcal C}(\mathcal D)
                   \supseteq\mathcal B_0,
 \qquad \mathcal C=\mathcal C_{\widehat{\g},k}.
\end{equation}

\subsection{Affine type A}\label{sec:A}

Let $\g=A_{r-1}$ and $k\geq1$. For
$\lambda=\sum_{i=1}^{r-1}\lambda_i\omega_i\in P_+^k$, the row
lengths are $l_i=\sum_{j=i}^{r-1}\lambda_j$ and $l_r=0$. Thus
\[
 \langle\lambda,\theta\rangle=l_1,\qquad
 \phi(\hat{\lambda})\equiv|\lambda|
       =\sum_{i=1}^{r-1}i\lambda_i\pmod r.
\]
Here $|\lambda|$ is the number of boxes. Let $\lambda_0=k-l_1$.

By the Pieri rule and Lemma~\ref{color}~(\ref{part.color.2}), each $\lambda_i>0$,
$0\leq i<r$, gives one summand of
$\hat{\omega_1}\htens\hat{\lambda}$ by adding a box to row $i+1$.
We delete a complete column of height $r$ if one occurs.
This decreases $\lambda_i$ by one and increases $\lambda_{i+1}$
by one, with indices taken modulo $r$. Thus the summands are
distinct. The product is simple precisely
when one label is $k$. These modules are simple currents by \cite{Li}.

By the simple current fusion rule \cite[Section~\sourceref{Gan}{3.1}]{Gan}, the
finite part of $\hat{k\omega_1}\htens\hat{\lambda}$ is
\begin{equation}\label{Aact}
 \sum_{j=0}^{r-2}\lambda_j\omega_{j+1}
 =k\omega_1+\sum_{j=1}^{r-1}\lambda_j(\omega_{j+1}-\omega_1),
 \qquad \omega_r=\omega_0=0.
\end{equation}
In particular, $\hat{k\omega_i}\htens\hat{k\omega_j}=\hat{k\omega_{i+j}}$
with indices taken modulo $r$. Hence
$\mathfrak{sc}=\langle\hat{k\omega_1}\rangle$ and
$\Irr\mathfrak{sc}\cong\Z_r\cong Z(\SU(r))$.

Let $k\geq2$.

\begin{lemm}\label{Aadj}
If a premodular subcategory $\mathcal B$ contains a simple object
that is not a simple current, then $\mathcal B$ contains
$\hat{v_0}:=\widehat{\omega_1+\omega_{r-1}}$.
\end{lemm}
\begin{proof}
We recall the argument of \cite[Lemma~\sourceref{Xu1}{2.30} (\sourceref{Xu1}{1})]{Xu1}.
By the one box rule,
\begin{equation}\label{AV}
 \hat{\omega_1}\htens\hat{\omega_1}^{\,*}
 =\hat{\omega_1}\htens\hat{\omega_{r-1}}
 =\zero\oplus\hat{v_0}.
\end{equation}
For a simple object $\hat{\mu}\in\mathcal B$ which is not a simple
current, $\hat{\omega_1}\htens\hat{\mu}$ has at least two summands.
By \eqref{hom},
\[
 2\leq(\hat{\omega_1}\hat{\mu},\hat{\omega_1}\hat{\mu})
    =1+(\hat{v_0},\hat{\mu}\hat{\mu}^*).
\]
Hence $\hat{v_0}<\hat{\mu}\hat{\mu}^*\in\mathcal B$.
\end{proof}

\begin{lemm}\label{Apower}
\begin{enumerate}
\item\label{part.Apower.1} $\zero$ is a direct summand of $\hat{\omega_1}^{\,r}$ and
of $(\hat{\omega_1}^{\,*})^r$.

\item\label{part.Apower.2} $\Hom(\hat{\omega_1}^{\,m_1},\hat{\omega_1}^{\,m_2})=0$
if $m_1\not\equiv m_2\pmod r$.

\item\label{part.Apower.3} Any simple object $\hat{\lambda}$ is a direct
summand of $\hat{\omega_1}^{\,|\lambda|}$.
\end{enumerate}
\end{lemm}
\begin{proof}
For (\ref{part.Apower.1}) we fill a column of height $r$ and take duals. For (\ref{part.Apower.2})
every summand of $\hat{\omega_1}^{\,m}$ has color $m$ modulo $r$.
For (\ref{part.Apower.3}) we fill the diagram row by row, keeping $l_1\leq k$.
\end{proof}

\begin{lemm}\label{A0}
If $\phi(\hat{\lambda})=0$, then
$\hat{\lambda}\in\langle\hat{v_0}\rangle$. In particular,
$\mathcal B_0=\langle\hat{v_0}\rangle$.
\end{lemm}
\begin{proof}
By Lemma~\ref{Apower}, $\hat{\lambda}<\hat{\omega_1}^{\,rt}$
for some $t\geq0$. Since $\zero<(\hat{\omega_1}^{\,*})^r$,
by \eqref{AV} we have
\[
 \hat{\omega_1}^{\,r}
 <\hat{\omega_1}^{\,r}(\hat{\omega_1}^{\,*})^r
 \cong(\zero\oplus\hat{v_0})^r\in\langle\hat{v_0}\rangle.
\]
Thus $\hat{\lambda}\in\langle\hat{v_0}\rangle$. Conversely,
$\phi(\hat{v_0})=0$.
\end{proof}

\begin{prop}\label{Aphi}
If $k\geq2$ and $(r,k)\ne(2,2)$, then $\Phi$ gives a one-to-one correspondence
\[
 \left\{\begin{array}{c}
   \text{Subgroups of}\\
   Z(\SU(r))
 \end{array}\right\}
 \longleftrightarrow
 \left\{\begin{array}{c}
   \text{Premodular subcategories of }\mathcal{C}_{\hat{A}^{(1)}_{r-1},k}\\
   \text{containing a simple object}\\
   \text{which is not a simple current}
 \end{array}\right\}.
\]
For $d\mid r$, the subgroup generated by $d$ in $\Z_r$ corresponds
to $\langle\hat{\lambda}\mid d\text{ divides }|\lambda|\rangle$.
\end{prop}
\begin{proof}
By Lemmas~\ref{Aadj} and \ref{A0}, every $\mathcal B\in\mathcal P$
contains $\mathcal B_0$. Since $\hat{v_0}$ is not a simple current,
the assertion follows from Lemma~\ref{commonphi}~(\ref{part.commonphi.2}).
\end{proof}

\begin{exa}\label{Aex}
In type $A_3$ at level two we have
\[
 \ydiagram{1}\ \htens\ \ydiagram{1,1,1}
 \quad\Longrightarrow\quad
 \underbrace{\ydiagram{1,1,1,1}}_{\zero}
 \quad\oplus\quad
 \underbrace{\ydiagram{2,1,1}}_{\hat{v_0}} .
 \qquad
 \Irr\mathcal B_0=
 \left\{\,\emptyset,\quad\ydiagram{2,1,1},\quad\ydiagram{2,2}\,\right\}.
\]
Indeed, the three diagrams on the right are precisely those
with a multiple of four boxes in the $3$ by $2$ rectangle.
\end{exa}

We next discuss the relation between the subcategories of
$\mathfrak{sc}$ and those in $\mathcal P$. Recall that in type $A$
\[
 \langle\omega_i,\omega_j\rangle=\min\{i,j\}-\frac{ij}{r},
 \qquad 2\langle\omega_i,\rho\rangle=i(r-i).
\]
In particular,
\begin{equation}\label{Ah}
 h_{\hat{k\omega_i}}=\frac{ki(r-i)}{2r}\qquad(0\leq i\leq r).
\end{equation}

\begin{lemm}\label{Abraid}
For $k\geq1$, $1\leq i<r$ and $\lambda\in P_+^k$, we have
\begin{equation}\label{Aphase}
 \beta_{\hat{\lambda},\hat{k\omega_i}}\circ
 \beta_{\hat{k\omega_i},\hat{\lambda}}
 =\exp\left(-2\pi\mathrm i\,\frac{i|\lambda|}{r}\right)
                  \id_{\hat{k\omega_i}\htens\hat{\lambda}}.
\end{equation}
In particular, the double braiding is the identity if and only
if $i\phi(\hat{\lambda})\equiv0\pmod r$.
\end{lemm}
\begin{proof}
We first consider $\hat{k\omega_1}$. Substituting \eqref{Aact}
in the balance equation \eqref{balall}, we see that the terms
quadratic in the $\lambda_j$ cancel, since
\[
 \langle\omega_{i+1}-\omega_1,\omega_{j+1}-\omega_1\rangle
       =\langle\omega_i,\omega_j\rangle .
\]
For the terms depending on $k$ and the remaining terms, respectively,
we use
\[
 \langle\omega_1,\omega_1-\omega_{j+1}\rangle=\frac jr,
 \qquad \langle\rho,\omega_j+\omega_1-\omega_{j+1}\rangle=j.
\]
Consequently
\[
 h_{\hat{k\omega_1}}+h_{\hat{\lambda}}
              -h_{\hat{k\omega_1}\htens\hat{\lambda}}
 =\frac{1}{2(k+r)}
       \sum_{j=1}^{r-1}\lambda_j\left(\frac{2kj}{r}+2j\right)
 =\frac{|\lambda|}{r}.
\]
This proves \eqref{Aphase} for $i=1$. Since
$\hat{k\omega_i}=\hat{k\omega_1}^{\,i}$, the general case follows
by induction from the hexagon axiom as in Lemma~\ref{scalar}.
\end{proof}

For the following proposition and theorem we assume that
$k\geq2$ and $(r,k)\ne(2,2)$.

\begin{prop}\label{Aprop}
\begin{enumerate}
\item\label{part.Aprop.1} There is a one-to-one correspondence
\[
 \left\{\begin{array}{c}
   \text{Premodular subcategories}\\
   \text{of }\mathfrak{sc}
 \end{array}\right\}
 \longleftrightarrow
 \left\{\begin{array}{c}
   \text{Premodular subcategories of }\mathcal{C}_{\hat{A}^{(1)}_{r-1},k}\\
   \text{containing a simple object}\\
   \text{which is not a simple current}
 \end{array}\right\}
\]
given, for $i\mid r$, by
\[
 \langle\hat{k\omega_i}\rangle\longmapsto
 \langle\hat{\lambda}\mid i\col(\lambda)\equiv0\pmod r\rangle
 =\operatorname{Cent}_{\mathcal{C}_{\hat{A}^{(1)}_{r-1},k}}\bigl(\langle\hat{k\omega_i}\rangle\bigr).
\]

\item\label{part.Aprop.2} The correspondence is order-reversing.

\item\label{part.Aprop.3} The intersection of the two collections is empty.
\end{enumerate}
Consequently, there are $2(d(r)-1)$ proper nontrivial premodular
subcategories in $\mathcal{C}_{\hat{A}^{(1)}_{r-1},k}$, where $d(r)$ denotes the number of
positive divisors of $r$.
\end{prop}
\begin{proof}
Every subgroup of $\Z_r$ is generated by a unique positive divisor
$i$ of $r$. By Lemma~\ref{Abraid},
$\operatorname{Cent}_{\mathcal{C}_{\hat{A}^{(1)}_{r-1},k}}(\mathfrak{sc})=\mathcal B_0$. Thus (\ref{part.Aprop.1}) follows from
\eqref{correspondence} and Proposition~\ref{Aphi}. Taking centralizers
reverses inclusion, which gives (\ref{part.Aprop.2}). For (\ref{part.Aprop.3}), any subcategory in
$\mathcal P$ contains a simple object which is not a simple current.
Excluding $\langle\zero\rangle$ and $\mathcal{C}_{\hat{A}^{(1)}_{r-1},k}$ gives the desired number.
\end{proof}

We now give the prime decomposition of $\mathcal{C}_{\hat{A}^{(1)}_{r-1},k}$.

\begin{theo}\label{Athm}
\begin{enumerate}
\item\label{part.Athm.1} The premodular subcategory $\langle\hat{k\omega_i}\rangle$
with $i\mid r$ is modular if and only if
$\gcd(\frac ri,i)=1$ and $\gcd(\frac ri,k)=1$. In this case,
\[
 \mathcal{C}_{\hat{A}^{(1)}_{r-1},k}\cong\langle\hat{k\omega_i}\rangle\boxtimes
           \operatorname{Cent}_{\mathcal{C}_{\hat{A}^{(1)}_{r-1},k}}\bigl(\langle\hat{k\omega_i}\rangle\bigr).
\]
In particular, if $\gcd(r,k)=1$, then all simple currents
generate the modular (pointed) subcategory $\mathfrak{sc}$.

\item\label{part.Athm.2} There are $2(2^{\omega(r)-\omega(\gcd(r,k))}-1)$
proper nontrivial sub-MTCs in $\mathcal{C}_{\hat{A}^{(1)}_{r-1},k}$, where $\omega(r)$ denotes the number of
distinct prime divisors of $r$.

\item\label{part.Athm.3} If $\gcd(r,k)=1$, the prime decomposition of $\mathcal{C}_{\hat{A}^{(1)}_{r-1},k}$ is
\[
 \mathcal{C}_{\hat{A}^{(1)}_{r-1},k}\cong\operatorname{Cent}_{\mathcal{C}_{\hat{A}^{(1)}_{r-1},k}}\bigl(\langle\hat{k\omega_1}\rangle\bigr)
     \boxtimes\langle\hat{k\omega_{i_1}}\rangle\boxtimes\cdots
     \boxtimes\langle\hat{k\omega_{i_s}}\rangle,
\]
where $r=q_1^{b_1}\cdots q_s^{b_s}$, the $q_m$ are distinct primes,
$b_m\geq1$ and $i_m=\frac{r}{q_m^{b_m}}$ for $1\leq m\leq s$.

If $\gcd(r,k)\ne1$, let $j$ be the smallest positive divisor of $r$
such that $\gcd(\frac rj,j)=1$ and $\gcd(\frac rj,k)=1$.
If $j<r$, the prime decomposition of $\mathcal{C}_{\hat{A}^{(1)}_{r-1},k}$ is
\[
 \mathcal{C}_{\hat{A}^{(1)}_{r-1},k}\cong\operatorname{Cent}_{\mathcal{C}_{\hat{A}^{(1)}_{r-1},k}}\bigl(\langle\hat{k\omega_j}\rangle\bigr)
     \boxtimes\langle\hat{k\omega_{i_1}}\rangle\boxtimes\cdots
     \boxtimes\langle\hat{k\omega_{i_s}}\rangle,
\]
where $\frac rj=q_1^{b_1}\cdots q_s^{b_s}$, the $q_m$ are distinct
primes, $b_m\geq1$ and $i_m=\frac{r}{q_m^{b_m}}$ for $1\leq m\leq s$.
If $j=r$, $\mathcal{C}_{\hat{A}^{(1)}_{r-1},k}$ is prime.
\end{enumerate}
\end{theo}
\begin{proof}
(\ref{part.Athm.1}) Let $i\mid r$. An object $\hat{k\omega_j}$ in
$\langle\hat{k\omega_i}\rangle$ belongs to its M\"uger center if
and only if, for every $\hat{k\omega_{i'}}$ in this subcategory,
\[
 H=h_{\hat{k\omega_{i'+j}}}-h_{\hat{k\omega_{i'}}}
                          -h_{\hat{k\omega_j}}\in\Z
\]
by the balance equation \eqref{balall}. By \eqref{Ah},
$H\equiv-ki'j/r\pmod{\Z}$, where the indices are taken modulo $r$.
Writing $j=it$, $0\le t<r/i$, it suffices to take $i'=i$.
Thus the condition is $kit\equiv0\pmod{r/i}$, which has
$\gcd(\frac ri,ki)$ solutions. Hence the M\"uger center is
trivial if and only if $\gcd(\frac ri,i)=\gcd(\frac ri,k)=1$.
Now (\ref{part.Athm.1}) follows from Corollary~\sourceref{Mu}{3.5} and Theorem~\sourceref{Mu}{4.2} of \cite{Mu}.

(\ref{part.Athm.2}) By (\ref{part.Athm.1}), each prime power exactly dividing $r$ divides either
$i$ or $r/i$, and those dividing $r/i$ are relatively prime to $k$.
Conversely, any product of such prime powers relatively prime to
$k$ can be taken as $r/i$. Excluding $i=r$, we have
$2^{\omega(r)-\omega(\gcd(r,k))}-1$ choices of $i$. By
Proposition~\ref{Aprop} each of the corresponding modular
subcategories gives one more by taking its centralizer.

(\ref{part.Athm.3}) When $\gcd(r,k)=1$, we take $j=1$ in the proof. In either
case $j$ is the product of the full prime powers in $r$ whose
primes divide $k$. By (\ref{part.Athm.1}), every modular subcategory of $\mathfrak{sc}$
is contained in $\langle\hat{k\omega_j}\rangle$. If $j<r$, the subcategories
$\langle\hat{k\omega_{i_m}}\rangle$ have relatively prime orders $q_m^{b_m}$
and centralize each other, since $r\mid i_m i_{m'}$ for $m\ne m'$.
Each of them is prime by (\ref{part.Athm.1}), since a proper nontrivial divisor
of $q_m^{b_m}$ is not relatively prime to its complementary divisor.
Thus
\[
 \langle\hat{k\omega_j}\rangle\cong
 \langle\hat{k\omega_{i_1}}\rangle\boxtimes\cdots\boxtimes
 \langle\hat{k\omega_{i_s}}\rangle.
\]

Finally, let $\mathcal B$ be a modular subcategory of
$\operatorname{Cent}_{\mathcal{C}_{\hat{A}^{(1)}_{r-1},k}}(\langle\hat{k\omega_j}\rangle)$. If $\mathcal B$ is pointed,
it is contained in $\langle\hat{k\omega_j}\rangle$ and hence is trivial.
Otherwise $\operatorname{Cent}_{\mathcal{C}_{\hat{A}^{(1)}_{r-1},k}}(\mathcal B)$ is pointed by Proposition~\ref{Aprop}. It is modular and contains $\langle\hat{k\omega_j}\rangle$.
By maximality it equals $\langle\hat{k\omega_j}\rangle$. Thus
$\mathcal B=\operatorname{Cent}_{\mathcal{C}_{\hat{A}^{(1)}_{r-1},k}}(\langle\hat{k\omega_j}\rangle)$.
This centralizer contains $\hat{v_0}$ and is therefore prime.
For $j=1$ it is $\langle\hat{\omega_1+\omega_{r-1}}\rangle$, and for $j=r$
it is $\mathcal{C}_{\hat{A}^{(1)}_{r-1},k}$. This proves (\ref{part.Athm.3}).
\end{proof}

\begin{exa}\label{Aexample}
Let $r=12$ and $k=2$. Then $j=4$, $r/j=3$ and
\[
 \mathcal C_{\hat A_{11}^{(1)},2}
 \cong\operatorname{Cent}_{\mathcal C_{\hat A_{11}^{(1)},2}}
       (\langle\hat{2\omega_4}\rangle)\boxtimes\langle\hat{2\omega_4}\rangle.
\]
In this case $\langle\hat{2\omega_4}\rangle$ is modular of order three,
and $\mathfrak{sc}$ is degenerate by Theorem~\ref{Athm}~(\ref{part.Athm.1}).
\end{exa}

\begin{rema}\label{A12}
For $A_1$ at level two the simple objects are
$\zero,\hat{\omega_1},\hat{2\omega_1}$ and
$\hat{\omega_1}^{\,2}=\zero\oplus\hat{2\omega_1}$.
Hence $\mathcal P$ consists of the whole category only,
$\mathcal B_0=\mathfrak{sc}$ and $\operatorname{Cent}_{\mathcal{C}_{\hat{A}^{(1)}_{r-1},k}}(\mathfrak{sc})=\mathfrak{sc}$. The only proper nontrivial
subcategory is degenerate, so the category is prime.
\end{rema}

\subsection{Affine type C}\label{sec:C}

We denote the module category of $L_{\hat C_r^{(1)}}(k,0)$ by
$\mathcal{C}_{\hat{C}^{(1)}_{r},k}$. Let $k\geq1$. For
$\lambda=\sum_{i=1}^r\lambda_i\omega_i\in P_+^k$ the row lengths
are $l_i=\sum_{j=i}^r\lambda_j$ for $1\leq i\leq r$. As in type
$A$, $\langle\lambda,\theta\rangle=l_1$. In this case
\[
 \phi(\hat{\lambda})\equiv\sum_{i=1}^r i\lambda_i
                       =\sum_{i=1}^r l_i\pmod2.
\]
\begin{lemm}\label{Cbox}
For $\lambda\in P_+^k$,
\[
 \hat{\omega_1}\htens\hat{\lambda}
   =\bigoplus_{\mu}\hat{\mu},\qquad
 \mu\in P_+^k,\quad \mu=\lambda\pm\square.
\]
Here one box is added or deleted within the $r\times k$ rectangle.
The product is simple if and only if $\hat{\lambda}$ is one of
the two simple currents $\zero$ and $\hat{k\omega_r}$.
\end{lemm}
\begin{proof}
In the finite case this is the Pieri rule for the symplectic
group (cf.\ Corollary~\sourceref{Ok}{3.6} (\sourceref{Ok}{1}) of \cite{Ok}). Since $\omega_1$
is of level one, the summand obtained by adding a box to the first
row when $l_1=k$ is omitted by the last assertion of Lemma~\ref{color}.

If $0<l_1<k$, we can add one box to the first row and delete one
box from the last nonzero row. Suppose that $l_1=k$. If there are
two different positive row lengths we can delete a box at the end
of the last row of either length. Otherwise the diagram is a
rectangle. If it has fewer than $r$ rows we can add a box in a new
row or delete a box from the last row. The remaining rectangle is
$k\omega_r$. It gives a simple current by \cite{Li}.
This proves the lemma.
\end{proof}

\begin{exa}\label{Cex}%
In type $C_3$ at level two we have
\[
 \ydiagram{1}\ \htens\ \ydiagram{2,1}
 \quad\Longrightarrow\quad
 \underbrace{\ydiagram{2,2}\ \oplus\ \ydiagram{2,1,1}}_{\text{adding one box}}
 \qquad\oplus\qquad
 \underbrace{\ydiagram{1,1}\ \oplus\ \ydiagram{2}}_{\text{deleting one box}} .
\]
Adding a box to the first row gives $[3,1]$ of level three, which is omitted.
\end{exa}

By Lemma~\ref{Cbox} the only nontrivial pointed subcategory is
\[
 \mathfrak{sc}=\langle\hat{k\omega_r}\rangle,\qquad
 \Irr\mathfrak{sc}\cong\Z_2\cong Z(\Usp(2r)).
\]
For the rest of this subsection, except in Lemma~\ref{Cbraid}, let $k\geq2$.

\begin{lemm}\label{Ctwo}
The premodular subcategories $\langle\hat{2\omega_1}\rangle$ and
$\langle\hat{\omega_2}\rangle$ of $\mathcal{C}_{\hat{C}^{(1)}_{r},k}$ are equal.
\end{lemm}
\begin{proof}
We employ the Young diagram method to calculate the fusion
products in affine type $C$ (cf.\ \cite{Cu,CK}).

\jumpmark{Ctwo.Step1}\emph{Step 1.} We first decompose the tensor product in
finite type $C$ (cf.\ \cite{BKW,Ok}). In particular, the action
of one box $\omega_1$ on a Young diagram is given by adding or
deleting one box, keeping only the legal diagrams.

\emph{Step 2.} We examine each direct summand obtained in
\emph{Step~\hyperlink{Ctwo.Step1}{1}}. Let $l_1$ be the length of the first row. If
$l_1\leq k$, we retain the diagram. If $l_1=k+1$, we omit it.
For the diagrams below with $l_1>k+1$, we remove a boundary strip
of length $h_1=2(l_1-k-1)$
from the end of the first row, going to the left and down along
the boundary. The sign is $(-1)^{r_1}$, where $r_1$ is the number
of rows traversed by the strip (cf.\ Table~\sourceref{CK}{1} of \cite{CK}).

On the one hand, in the finite case we have
\begin{equation}\label{Cfinite}
 \begin{aligned}
 2\omega_1\otimes2\omega_1
   &=\mathbf0\oplus2\omega_1\oplus4\omega_1\oplus\omega_2\\
   &\quad\oplus(2\omega_1+\omega_2)\oplus2\omega_2,
 \end{aligned}
\end{equation}
with Young diagrams as follows.
\[
 {\ydiagram{2}}^2\quad\Longrightarrow\quad
 \emptyset\qquad\ydiagram{2}\qquad\ydiagram{4}\qquad
 \ydiagram{1,1}\qquad\ydiagram{3,1}\qquad\ydiagram{2,2}
\]
Take $k=2$ for example. The penultimate diagram is omitted.
For the third diagram we remove a boundary strip of length
$2(4-2-1)=2$. Thus
\[
 \begin{tikzpicture}[x=1.15em,y=1.15em,baseline=.75em,line width=.42pt]
 \fill[black!18] (2,0) rectangle (4,1);
 \draw (0,0) rectangle (4,1);
 \foreach \a in {1,2,3}{\draw (\a,0)--(\a,1);}
 \end{tikzpicture}
 \quad\xrightarrow{\ h_1=2\ }\quad -\ydiagram{2}.
\]
The second and third summands in \eqref{Cfinite} cancel each
other. Hence
\[
 \hat{2\omega_1}\htens\hat{2\omega_1}
 =\zero\oplus\hat{\omega_2}\oplus\hat{2\omega_2}.
\]
If $k=3$, only the third diagram is omitted and we have
\[
 \hat{2\omega_1}\htens\hat{2\omega_1}
  =\zero\oplus\hat{2\omega_1}\oplus\hat{\omega_2}\oplus
            \widehat{2\omega_1+\omega_2}\oplus\hat{2\omega_2}.
\]
If $k\geq4$, all six summands in \eqref{Cfinite} are retained.
Thus for all $r,k\geq2$, $\hat{\omega_2}$ is a direct summand of
$\hat{2\omega_1}\htens\hat{2\omega_1}$, which implies that
$\hat{\omega_2}\in\langle\hat{2\omega_1}\rangle$.

On the other hand, apply the above calculation to $C_k$ at level
$r$. By the level-rank duality for type $C$
(cf.\ \cite[Section~\sourceref{Cu}{4}, p.~\sourceref{Cu}{396}]{Cu}), transposing the three Young
diagrams gives the same fusion coefficient for $C_r$ at level $k$.
Since $[2]^t=[1^2]$ and $[1^2]^t=[2]$, we obtain
\[
 \hat{2\omega_1}<\hat{\omega_2}\htens\hat{\omega_2}.
\]
This proves the lemma.
\end{proof}

\begin{lemm}\label{C0}
If $\mathcal B\in\mathcal P$, then
$\mathcal B_0=\langle\hat{2\omega_1}\rangle=\langle\hat{\omega_2}\rangle\subseteq\mathcal B$.
In particular, if $\Phi(\mathcal B)=0$, then
$\mathcal B=\langle\hat{2\omega_1}\rangle$.
\end{lemm}
\begin{proof}
Let $\hat{\mu}\in\mathcal B$ be a simple object which is not
a simple current. By Lemma~\ref{Cbox}, $\hat{\omega_1}\htens\hat{\mu}$
has at least two direct summands. Since
$\hat{\omega_1}^{\,2}=\zero\oplus\hat{\omega_2}\oplus\hat{2\omega_1}$,
we have
\[
 \begin{aligned}
 2&\leq(\hat{\omega_1}\hat{\mu},\hat{\omega_1}\hat{\mu})
   =(\hat{\omega_1}^{\,2},\hat{\mu}\hat{\mu}^*)\\
  &=(\zero,\hat{\mu}\hat{\mu}^*)+
     (\hat{2\omega_1},\hat{\mu}\hat{\mu}^*)+
     (\hat{\omega_2},\hat{\mu}\hat{\mu}^*).
 \end{aligned}
\]
Thus either $\hat{2\omega_1}$ or $\hat{\omega_2}$ appears in
$\hat{\mu}\hat{\mu}^*$. By Lemma~\ref{Ctwo} both belong to
$\mathcal B$.

Conversely, if $\phi(\hat{\lambda})=0$, then
$\hat{\lambda}<\hat{\omega_1}^{\,m}$ for some $m$, since one
box generates all the irreducible modules in type $C$. In fact,
we add the boxes row by row and every intermediate diagram is
legal by Lemma~\ref{Cbox}. Since
each summand of $\hat{\omega_1}^{\,m}$ has color $m\pmod2$, we have $m=2m_1$.
Then
\[
 \hat{\lambda}<(\hat{\omega_1}^{\,2})^{m_1}
  =(\zero\oplus\hat{\omega_2}\oplus\hat{2\omega_1})^{m_1}
    \in\langle\hat{2\omega_1}\rangle
\]
by Lemma~\ref{Ctwo}. This proves the lemma.
\end{proof}

\begin{prop}\label{Cprop}
For $k\geq2$, $\Phi$ gives a one-to-one correspondence
\[
 \left\{\begin{array}{c}
   \text{Subgroups of}\\
   Z(\Usp(2r))
 \end{array}\right\}
 \longleftrightarrow
 \left\{\begin{array}{c}
   \text{Premodular subcategories of }\mathcal{C}_{\hat{C}^{(1)}_{r},k}\\
   \text{containing a simple object}\\
   \text{which is not a simple current}
 \end{array}\right\}.
\]
\end{prop}
\begin{proof}
By Lemma~\ref{C0}, every member of $\mathcal P$ contains
$\mathcal B_0=\langle\hat{\omega_2}\rangle$. Since $\hat{\omega_2}$
is not a simple current, Lemma~\ref{commonphi}~(\ref{part.commonphi.2})
applies. In fact $\Phi$ sends $\mathcal B_0$ to $0$ and the whole
category to $\Z_2$.
\end{proof}

In type $C$ we have $\langle\omega_i,\omega_j\rangle
=\frac12\min\{i,j\}$. In terms of the row lengths,
\begin{equation}\label{Ch}
 h_{\hat{\lambda}}
   =\frac{1}{4(k+r+1)}\sum_{i=1}^r l_i\big(l_i+2(r+1-i)\big).
\end{equation}

\begin{lemm}\label{Cbraid}
For $k\geq1$ and $\lambda\in P_+^k$ we have
\[
 \beta_{\hat{\lambda},\hat{k\omega_r}}\circ
 \beta_{\hat{k\omega_r},\hat{\lambda}}
 =(-1)^{|\lambda|}\id_{\hat{k\omega_r}\htens\hat{\lambda}},
 \qquad |\lambda|=\sum_{i=1}^r l_i .
\]
In particular, the double braiding is the identity if and only if
$\phi(\hat{\lambda})=0$.
\end{lemm}
\begin{proof}
By the simple current fusion rule \cite[Section~\sourceref{Gan}{3.3}]{Gan},
the diagram of $\hat{k\omega_r}\htens\hat{\lambda}$ is obtained
by rotating the complement of $\lambda$ in the $r$ by $k$
rectangle through $180^\circ$. Indeed, there are $\lambda_j$ columns
of height $j$, including $\lambda_0=k-l_1$ empty columns. Reversing
the affine Dynkin labels changes height $j$ to $r-j$. For $r=3$ and $k=4$,
\[
 \ydiagram{3,2}
 \quad\longrightarrow\quad
 \vcenter{\hbox{\begin{tikzpicture}[x=1.12em,y=-1.12em,line width=.42pt]
 \fill[black!18] (3,0)--(4,0)--(4,3)--(0,3)--(0,2)--(2,2)--(2,1)--(3,1)--cycle;
 \draw (0,0) rectangle (4,3);
 \foreach \i in {1,2,3} {\draw (\i,0)--(\i,3);}
 \foreach \i in {1,2} {\draw (0,\i)--(4,\i);}
 \draw[line width=.82pt] (3,0)--(3,1)--(2,1)--(2,2)--(0,2);
 \end{tikzpicture}}}
 \quad\xrightarrow{\ 180^\circ\ }\quad
 \ydiagram{4,2,1}.
\]
Thus the row lengths are $k-l_r,\ldots,k-l_1$. Reversing
the order of summation in \eqref{Ch}, we obtain
\[
 \begin{aligned}
 h_{\hat{k\omega_r}\htens\hat{\lambda}}-h_{\hat{k\omega_r}}
  &=\frac{1}{4(k+r+1)}
       \sum_{i=1}^r\big((k-l_i)(k-l_i+2i)-k(k+2i)\big)\\
  &=h_{\hat{\lambda}}-\frac12\sum_{i=1}^r l_i .
 \end{aligned}
\]
The assertion follows from the balance equation \eqref{balall}.
\end{proof}

\begin{theo}\label{Cthm}
For $k\geq2$ there are precisely two proper nontrivial premodular
subcategories in $\mathcal{C}_{\hat{C}^{(1)}_{r},k}$,
\[
 \langle\hat{2\omega_1}\rangle\quad\text{and}\quad\langle\hat{k\omega_r}\rangle.
\]
They are centralizers of each other. Furthermore, they are both
modular if and only if $k$ and $r$ are both odd. In this case
the prime decomposition is
\[
 \mathcal{C}_{\hat{C}^{(1)}_{r},k}\cong\langle\hat{2\omega_1}\rangle\boxtimes\langle\hat{k\omega_r}\rangle.
\]
Otherwise $\mathcal{C}_{\hat{C}^{(1)}_{r},k}$ is prime.
\end{theo}
\begin{proof}
By Proposition~\ref{Cprop} the two subcategories are precisely
$\mathcal B_0$ and $\mathfrak{sc}$. By Lemma~\ref{Cbraid},
$\operatorname{Cent}_{\mathcal{C}_{\hat{C}^{(1)}_{r},k}}(\langle\hat{k\omega_r}\rangle)=\langle\hat{2\omega_1}\rangle$.
Hence $\operatorname{Cent}_{\mathcal{C}_{\hat{C}^{(1)}_{r},k}}(\langle\hat{2\omega_1}\rangle)=\langle\hat{k\omega_r}\rangle$.
As $\phi(\hat{k\omega_r})\equiv rk\pmod2$, the simple current
$\hat{k\omega_r}$ centralizes itself if and only if $rk$ is even.
Thus $\mathfrak{sc}$ is non-degenerate if and only if $rk$ is
odd. By \cite{Mu}, the same is true for $\mathcal B_0$, and in
this case their Deligne product is equivalent to $\mathcal{C}_{\hat{C}^{(1)}_{r},k}$.
Since we have exhausted all the proper nontrivial subcategories,
both factors are prime. If $rk$ is even, $\mathcal{C}_{\hat{C}^{(1)}_{r},k}$ itself is prime.
\end{proof}

\subsection{Affine type B}\label{sec:B}

In types $A$ and $C$ we have obtained all the irreducible
modules by adding one box at a time. We first determine which
modules can be obtained in this way in types $B$ and $D$.

Let $\g=B_r$ or $D_r$ and $N=2r+1$ or $2r$, respectively.
We have $h^\vee=N-2$. For $\lambda=\sum_{i=1}^r\lambda_i\omega_i
\in P_+$, let $l_i$ be the length of the $i$th row of its
Young diagram, counting a half box as $\frac12$ (cf.\ Table~\sourceref{CK}{2}
of \cite{CK}). In type $B$ we have
\[
 l_i=\sum_{j=i}^{r-1}\lambda_j+\frac{\lambda_r}2
       \quad(1\leq i<r),\qquad l_r=\frac{\lambda_r}2.
\]
In type $D$ we have
\[
 l_i=\sum_{j=i}^{r-2}\lambda_j+
       \frac{\lambda_{r-1}+\lambda_r}2\quad(1\leq i<r),\qquad
 l_r=\frac{|\lambda_r-\lambda_{r-1}|}2.
\]
If $\lambda_r>\lambda_{r-1}$ we give the diagram the sign $+$,
and if $\lambda_r<\lambda_{r-1}$ we give it the sign $-$.
There is no sign when $l_r=0$. Thus for the sign $+$ the last
two Dynkin labels are $l_{r-1}-l_r$ and $l_{r-1}+l_r$, respectively.
For the sign $-$ they are interchanged. In both types
\[
 l_1\geq\cdots\geq l_r\geq0,\qquad
 \langle\lambda,\theta\rangle=l_1+l_2.
\]

In type $D$ the \emph{signed} length of the last row is
$(\lambda_r-\lambda_{r-1})/2$. The $l_i$ are either all integers
or all in $\Z+\frac12$.
In the first case we have an ordinary diagram $[l_1,\ldots,l_r]$.
In the second case the diagram has a half column $\Delta$ of
height $r$. We have $[1]=\omega_1$, $[2]=2\omega_1$ and
$[1^2]=v_0$. In particular, $[1^2]=2\omega_2$ for $B_2$.
In type $B$,
\[
 [1^j]=\omega_j\quad(1\leq j\leq r-1),\qquad
 [1^r]=2\omega_r,\qquad [\Delta]=\omega_r.
\]
In type $D$, $[1^j]=\omega_j$ for $1\leq j\leq r-2$ and
\[
 [1^{r-1}]=\omega_{r-1}+\omega_r,\qquad
 \begin{array}{ll}
 [1^r]_- =2\omega_{r-1},& [\Delta]_-=\omega_{r-1},\\
 {}[1^r]_+ =2\omega_r,& [\Delta]_+=\omega_r.
 \end{array}
\]

We use the orthogonal Pieri rules \cite{BKW,Ok}.

\begin{lemm}\label{onebox}%
For $\lambda\in P_+^k$, $\hat{\omega_1}\htens\hat{\lambda}$ is
multiplicity-free. Its summands are indexed by
$\mu=\lambda\pm\square\in P_+^k$ (one full box, half column
unchanged) together with
\[
 \begin{array}{ccll}
 \text{\hypertarget{part.onebox.1}{(1)}} & B_r & \lambda
     & \text{if }l_r>0,\\
 \text{\hypertarget{part.onebox.2}{(2)}} & D_r & [l_1,\ldots,l_r]_{\mp}
     & \text{if }\lambda=[l_1,\ldots,l_r]_{\pm}\text{ and }l_r=\tfrac12.
 \end{array}
\]
In type $D$, adding or deleting a box preserves the sign unless
row $r$ appears (both signs) or disappears (no sign).
\end{lemm}

\begin{proof}
\emph{Step 1.}
By \cite[p.~\sourceref{Br}{492},
(\sourceref{Br}{1})--(\sourceref{Br}{3})]{Br},
the finite tensor product $\omega_1\otimes\lambda$
is multiplicity-free. We change one row length by $\pm1$
and retain only the legal diagrams, using the signed
length of the last row in type $D$.
For ordinary diagrams see also
\cite[Corollary~\sourceref{Ok}{3.6}]{Ok}.

In type $B$ the original diagram also occurs if and
only if $l_r>0$, including the case $l_r=\frac12$.
For an ordinary diagram this amounts to extending the
first column from $r$ to $r+1$ boxes and replacing it
by its complementary column of height $r$.

In type $D$, if a box can be added to an empty $r$th
row, the two changes $0\mapsto1$ and $0\mapsto-1$
give the signs $+$ and $-$, respectively.
If $l_r=\frac12$, subtracting $1$ from $\frac12$
or adding $1$ to $-\frac12$ changes the sign without
changing the diagram. A signed length of $1$ or $-1$
becomes $0$ on deleting the last box.
In all other cases, a signed diagram retains its sign.

\emph{Step 2.} Since $\omega_1$ has level one, by the last
assertion of Lemma~\ref{color} we omit precisely the diagrams for which
the lengths of the first two rows add up to $k+1$.
The additional summands in (\hyperlink{part.onebox.1}{1}) and (\hyperlink{part.onebox.2}{2})
have the same row lengths as $\lambda$ and hence are retained.
\end{proof}

For example, at level two we have the following fusion products.
The two columns of height four in type $D_4$ give
$\hat{2\omega_4}$ and $\hat{2\omega_3}$, respectively.
\[
 \begin{array}{c|c|c}
  & B_3 & D_4\\
  \ydiagram{1}\ \htens\ \ydiagram{1,1,1}
  &\ydiagram{1,1}\ \oplus\ \ydiagram{1,1,1}
  &\ydiagram{1,1}\ \oplus\
       {\ydiagram{1,1,1,1}}_+\ \oplus\ {\ydiagram{1,1,1,1}}_-\\
  \hat{\omega_1}\htens\hat{\omega_r}
  &{\spincolumn{3}{1}}\ \oplus\ {\spincolumn{3}{0}}
  &{\spincolumn{4}{1}}_{+}\ \oplus\ {\spincolumn{4}{0}}_{-}
 \end{array}
\]
In the first row $[2,1,1]$ is omitted since its level is three.
In the second row only the second summand remains at level one.

\begin{lemm}\label{BDpower}
For $\lambda\in P_+^k$, let $m$ be the number of full boxes in
its Young diagram.
\begin{enumerate}
\item\label{part.BDpower.1} An irreducible module $\hat{\lambda}$ is a direct
summand of a power of $\hat{\omega_1}$ if and only if its Young
diagram has no half column. In this case
\[
 \hat{\lambda}<\hat{\omega_1}^{\,m},\qquad m=l_1+\cdots+l_r.
\]

\item\label{part.BDpower.2} If the diagram has a half column, then
\[
 \hat{\lambda}<\hat{\omega_s}\htens\hat{\omega_1}^{\,m},\qquad
 m=l_1+\cdots+l_r-\frac r2,
\]
where $s=r$ in type $B$. In type $D$, $s=r$ or $r-1$ according
as the sign of the diagram is $+$ or $-$. In particular,
$\hat{\omega_1}$ and $\hat{\omega_r}$ together generate the
whole category in both types.
\end{enumerate}
\end{lemm}
\begin{proof}
Starting with the empty diagram, an operation in Lemma~\ref{onebox} never introduces a half column. Conversely, for
an ordinary diagram we add one box at a time, filling the first
row, then the second row, and so on. In type $D$ we choose the
required sign on adding the first box in row $r$. At each step
the sum of the first two row lengths is at most $l_1+l_2\leq k$.
Thus no intermediate summand is omitted. This proves (\ref{part.BDpower.1}).

For (\ref{part.BDpower.2}), start with the indicated half column and add the $m$
full boxes in the same order. Again the level at each step
is at most $l_1+l_2\leq k$. Finally, in type $D$,
$\hat{\omega_{r-1}}<\hat{\omega_1}\htens\hat{\omega_r}$ even
when $k=1$. This proves (\ref{part.BDpower.2}).
\end{proof}

We also need the fusion product with a half column.

\begin{lemm}\label{BDspin}
For $\lambda\in P_+^k$ and a half column $\omega_s$,
\[
 \hat{\lambda}\htens\hat{\omega_s}=\bigoplus_{\mu}\hat{\mu},
 \qquad \mu\in P_+^k,\quad
 l_i(\mu)=l_i(\lambda)\pm\tfrac12\quad(1\leq i\leq r).
\]
In type $B$ the signs are arbitrary. In type $D$ we use the signed
length of row $r$ in both diagrams and require
$\#\{i\mid l_i(\mu)<l_i(\lambda)\}\equiv r-s\pmod2$.
\end{lemm}
\begin{proof}
	By \cite[Chapter~\sourceref{BD}{VI},
	Lemma~\sourceref{BD}{6.3}]{BD}, the weights of
	$\omega_s$ are $(\pm\frac12,\ldots,\pm\frac12)$,
	each with multiplicity one. In type $D$ the number
	of minus signs is even for $s=r$ and odd for $s=r-1$.
	
	For $\mu\in P_+$, the multiplicity of $\mu$ in
	$\lambda\otimes\omega_s$ equals that of $\mu-\lambda$
	in $\omega_s$ provided that
	$\mu-\lambda+(\lambda_j+1)\alpha_j$ is not a weight
	of $\omega_s$ for any $j$
	\cite[(\sourceref{UW}{7})]{UW}.
	This condition always holds. Indeed, the $j$th Dynkin
	label of $\mu-\lambda+(\lambda_j+1)\alpha_j$ is
	\[
	\mu_j-\lambda_j+2(\lambda_j+1)
	=\mu_j+\lambda_j+2\geq2,
	\]
	whereas the Dynkin labels of the weights of $\omega_s$
	are $0$ or $\pm1$.
	
	Thus we add or delete half a box in each row and
	retain all legal diagrams, each occurring once.
	Since $\omega_s$ has level one, the assertion follows
	from Lemma~\ref{color}~(\ref{part.color.2}).
\end{proof}

Starting with the half column of $\omega_r$, the signs
$+,-,\ldots,-$ give one box. Thus $\hat{\omega_1}<\hat{\omega_r}^{\,2}$
in type $B$ and in type $D$ of odd rank, while
$\hat{\omega_1}<\hat{\omega_r}\htens\hat{\omega_{r-1}}$
in type $D$ of even rank. By Lemma~\ref{BDpower} the indicated
half columns generate the whole category.

For the next two lemmas we assume $k\geq2$.

\begin{lemm}\label{sc}
The simple currents are $\zero,\hat{k\omega_1}$ for type $B$ and
$\zero,\hat{k\omega_1},\hat{k\omega_{r-1}},\hat{k\omega_r}$ for type $D$.
For any other simple object $\hat{\lambda}$,
$\hat{\omega_1}\htens\hat{\lambda}$ has at least two distinct
direct summands.
\end{lemm}
\begin{proof}
The modules listed above are simple currents by \cite{Li}.
Next, let $\hat{\lambda}$ be different from the above simple
currents. We use Lemma~\ref{onebox} to show that
$\hat{\omega_1}\htens\hat{\lambda}$ has at least two direct summands.

\emph{Case 1.} $\g=B_r$ and $l_r>0$.
One direct summand is $\hat{\lambda}$ itself. If $l_r\geq1$,
we can delete one box from the last row. If $l_r=\frac12$ and
$l_1>\frac12$, we can delete one box from the last row of length
greater than $\frac12$. If $l_1=\frac12$, we can add a box to
the first row since $k\geq2$.

\emph{Case 2.} $\g=B_r$ and $l_r=0$, or $\g=D_r$.
If there are at least two different positive row lengths,
we can delete a box from the last row of each of two different
lengths. In type $D$, for a row of length $\frac12$ we change
the sign of the diagram instead.

It remains to consider a rectangle of height $j$ and width $l>0$.
If $l_1+l_2<k$, we can add a box to the first row and delete a box
from the last nonzero row, changing the sign instead of deleting
a box when $l=\frac12$. Let $l_1+l_2=k$. If $j=1$, then
$\lambda=k\omega_1$. If $2\leq j<r$, we can delete a box from
row $j$ or add a box to row $j+1$. Finally, $j=r$ in type $D$
gives $k\omega_{r-1}$ or $k\omega_r$. These are exactly the
excluded cases.

As the fusion product of a simple current and a simple object is
simple, there are no other simple currents. This finishes the proof.
\end{proof}

By Lemma~\ref{onebox}, with $[1^2]=v_0$, we have
\begin{equation}\label{oneboxsquare}
 \hat{\omega_1}^{\,2}=\zero\oplus\hat{v_0}\oplus\hat{2\omega_1}.
\end{equation}
Let $\hat\mu$ be a simple object which is not a simple current.
By Lemma~\ref{sc} and \eqref{hom},
\begin{equation}\label{BDhom}
 \begin{aligned}
 2&\leq(\hat{\omega_1}\hat{\mu},\hat{\omega_1}\hat{\mu})
    =(\hat{\omega_1}^{\,2},\hat{\mu}\hat{\mu}^*)\\
  &=1+(\hat{v_0},\hat{\mu}\hat{\mu}^*)+
                         (\hat{2\omega_1},\hat{\mu}\hat{\mu}^*).
 \end{aligned}
\end{equation}
Thus either $\hat{v_0}$ or $\hat{2\omega_1}$ occurs in
$\hat{\mu}\hat{\mu}^*$. Here $\hat{\mu}$ need not be self-dual in type $D$ of odd rank.

\begin{lemm}\label{twobox}
For $k\geq3$, the premodular subcategories
$\langle\hat{v_0}\rangle$ and $\langle\hat{2\omega_1}\rangle$ of $\mathcal{C}_{\widehat{\mathfrak{g}},k}$ are equal.
For $k=2$, $\langle\hat{2\omega_1}\rangle$ is a proper subcategory of
$\langle\hat{v_0}\rangle$. In both cases
\[
 \langle\hat{v_0}\rangle=\langle\hat{\omega_1}^2\rangle.
\]
\end{lemm}
\begin{proof}
As in Lemma~\ref{Ctwo}, we proceed in two steps.

\jumpmark{twobox.Step1}\emph{Step 1.}
For $[0]=\mathbf0$, $[1^2]=v_0$ and $[2]=2\omega_1$, the Pieri rules
\cite{BKW}, \cite[Theorems~\sourceref{Ok}{3.2} and \sourceref{Ok}{4.1}]{Ok} give
\begin{align}
 [1^2]\otimes[1^2]
 &= [0]\oplus[1^2]\oplus[2]\oplus[1^4]
    \oplus[2,1,1]\oplus[2,2],\label{vv}\\
 {}[2]\otimes[2]
 &= [0]\oplus[1^2]\oplus[2]\oplus[4]
    \oplus[3,1]\oplus[2,2],\label{tt}
\end{align}
with Young diagrams as follows.
\[
\begin{aligned}
 {\ydiagram{1,1}}^2 &\Longrightarrow \emptyset
 &&\ydiagram{1,1} &&\ydiagram{2} &&\ydiagram{1,1,1,1}
 &&\ydiagram{2,1,1} &&\ydiagram{2,2}\\
 {\ydiagram{2}}^2 &\Longrightarrow \emptyset
 &&\ydiagram{1,1} &&\ydiagram{2} &&\ydiagram{4}
 &&\ydiagram{3,1} &&\ydiagram{2,2}
\end{aligned}
\]
Taking complementary columns \cite[p.~\sourceref{CK}{344}, (\sourceref{CK}{5})--(\sourceref{CK}{7})]{CK},
we replace $[1^4]$ and $[2,1,1]$ by $[1]$ and $[2,1]$ in $B_2$,
and $[1^4]$ by $[1^3]$ in $B_3$. In $D_4$,
$[1^4]=[1^4]_-\oplus[1^4]_+=2\omega_3\oplus2\omega_4$.

\emph{Step 2.} We retain a summand of \emph{Step~\hyperlink{twobox.Step1}{1}} if
$l_1+l_2\leq k$ and omit it if $l_1+l_2=k+1$. For $[2,2]$ and $[3,1]$ at $k=2$
we remove two boundary strips from the ends of the first and
second rows. By \cite[p.~\sourceref{CK}{343}, (\sourceref{CK}{2})]{CK}
their lengths and the sign are
\[
 h_1=h_2=l_1+l_2-k-1,\qquad (-1)^{r_1+r_2+1},
\]
where $r_i$ is the number of rows traversed by the $i$th strip.

On the one hand, let $k=2$ in \eqref{vv}. We omit the penultimate
diagram of level three. For the last diagram we remove one box
from each row.
\[
 \begin{tikzpicture}[x=1.15em,y=1.15em,baseline=.75em,line width=.42pt]
 \fill[black!18] (1,0) rectangle (2,2);
 \draw (0,0) rectangle (2,2);
 \draw (1,0)--(1,2) (0,1)--(2,1);
 \end{tikzpicture}
 \quad\xrightarrow{\ h_1=h_2=1\ }\quad
 (-1)^{1+1+1}\,\ydiagram{1,1}
 \quad=\quad -\,\ydiagram{1,1}.
\]
The second and last summands in \eqref{vv} cancel each other.
Hence
\begin{equation}\label{vv2}
 \hat{v_0}\htens\hat{v_0}
 =\zero\oplus\hat{2\omega_1}\oplus\widehat{[1^4]}.
\end{equation}
For $k=3$ we omit only $[2,2]$, and for $k\geq4$ we retain all
summands. Thus $\hat{2\omega_1}<\hat{v_0}\htens\hat{v_0}$ for $k\geq2$.

On the other hand, the last three diagrams in \eqref{tt} have
level four. We omit them for $k=3$ and retain all six for $k\geq4$.
Thus $\hat{v_0}<\hat{2\omega_1}\htens\hat{2\omega_1}$ for $k\geq3$.

It remains to calculate $\hat{2\omega_1}^{\,2}$ for $k=2$.
Since $[4]$ has no second row, we use \eqref{oneboxsquare}
and apply the two steps to the following products.
\[
 \begin{aligned}
 {}[2]\otimes[1]&=[1]\oplus[3]\oplus[2,1],\\
 {}[2]\otimes[1^2]&=[1^2]\oplus[2]\oplus[2,1,1]\oplus[3,1].
 \end{aligned}
\]
In the first product we omit $[3]$ and $[2,1]$. In the second
we omit $[2,1,1]$ ($[2,1]$ for $B_2$). For $[3,1]$ we obtain
\[
 \begin{tikzpicture}[x=1.15em,y=1.15em,baseline=.75em,line width=.42pt]
 \fill[black!18] (2,1) rectangle (3,2) (0,0) rectangle (1,1);
 \draw (0,0) rectangle (1,1) (0,1) rectangle (3,2);
 \draw (1,1)--(1,2) (2,1)--(2,2);
 \end{tikzpicture}
 \quad\xrightarrow{\ h_1=h_2=1\ }\quad -\,\ydiagram{2}.
\]
Thus the second and fourth summands cancel each other. It follows
that $\hat{2\omega_1}\htens\hat{\omega_1}=\hat{\omega_1}$ and
$\hat{2\omega_1}\htens\hat{v_0}=\hat{v_0}$. Multiplying
\eqref{oneboxsquare} by $\hat{2\omega_1}$, we obtain
\[
 \hat{\omega_1}^{\,2}
 =\hat{2\omega_1}\htens\hat{\omega_1}^{\,2}
 =\hat{2\omega_1}\oplus\hat{v_0}\oplus
      (\hat{2\omega_1}\htens\hat{2\omega_1}).
\]
Hence $\hat{2\omega_1}^{\,2}=\zero$, so
$\langle\hat{2\omega_1}\rangle\subsetneqq\langle\hat{v_0}\rangle$
by \eqref{vv2}. The last assertion follows from \eqref{oneboxsquare}.
\end{proof}

We now consider type $B$ with $k\geq2$. By Lemma~\ref{sc},
\[
 \mathfrak{sc}=\langle\hat{k\omega_1}\rangle,\qquad
 \Irr\mathfrak{sc}\cong\Z_2\cong Z(\Spin(2r+1)),\qquad
 \phi(\hat{\lambda})\equiv\lambda_r\pmod2 .
\]

\begin{lemm}\label{B0}
For $k\geq2$ we have
\[
 \mathcal B_0=\langle\hat{v_0}\rangle=\langle\hat{\omega_1}\rangle.
\]
If $k\geq3$ and $\mathcal B\in\mathcal P$, then
$\langle\hat{2\omega_1}\rangle=\mathcal B_0\subseteq\mathcal B$.
\end{lemm}
\begin{proof}
The condition $\phi(\hat{\lambda})=0$ means that $\lambda_r$ is
even, i.e., the diagram has no half column. Thus
$\mathcal B_0=\langle\hat{\omega_1}\rangle$ by Lemma~\ref{BDpower}.

We show that every such $\hat{\lambda}$ occurs in an even power
of $\hat{\omega_1}$. For example, in type $B_3$ each arrow below
is multiplication by one box followed by the choice of a summand.
\[
 \emptyset\longrightarrow\ydiagram{1}
 \longrightarrow\ydiagram{1,1}
 \longrightarrow\ydiagram{1,1,1}
 \longrightarrow\ydiagram{1,1,1}
 \longrightarrow\ydiagram{1,1}
 \longrightarrow\ydiagram{1}
 \longrightarrow\emptyset .
\]
In general, we fill a column of height $r$, retain it once by
Lemma~\ref{onebox}~(\hyperlink{part.onebox.1}{1}), and delete the boxes in reverse order.
All levels are at most two. Hence
\[
 \zero<\hat{\omega_1}^{\,2r+1},\qquad
 \hat{\lambda}<\hat{\omega_1}^{\,m}
       \ \Longrightarrow\ 
 \hat{\lambda}<\hat{\omega_1}^{\,m+2r+1}.
\]
One of these two exponents is even. Thus
$\mathcal B_0=\langle\hat{\omega_1}^{\,2}\rangle
=\langle\hat{v_0}\rangle$ by Lemma~\ref{twobox}.
For $k\geq3$ the last assertion follows from \eqref{BDhom} and
Lemma~\ref{twobox}.
\end{proof}

\begin{prop}\label{Bprop}
For $k\geq3$, $\Phi$ gives a one-to-one correspondence
\[
 \left\{\begin{array}{c}
   \text{Subgroups of}\\
   Z(\Spin(2r+1))
 \end{array}\right\}
 \longleftrightarrow
 \left\{\begin{array}{c}
   \text{Premodular subcategories of }\mathcal{C}_{\hat{B}^{(1)}_{r},k}\\
   \text{containing a simple object}\\
   \text{which is not a simple current}
 \end{array}\right\}.
\]
\end{prop}
\begin{proof}
By Lemma~\ref{B0}, every member of $\mathcal P$ contains
$\mathcal B_0=\langle\hat{\omega_1}\rangle$. Since $\hat{\omega_1}$
is not a simple current, Lemma~\ref{commonphi}~(\ref{part.commonphi.2})
applies. In fact $\mathcal B_0\mapsto0$ and
$\mathcal{C}_{\hat{B}^{(1)}_{r},k}\mapsto\Z_2$.
\end{proof}

We now calculate the double braiding with $\hat{k\omega_1}$
in types $B$ and $D$. Let $s,t$ be the indices of the
spin modules, namely $r$ in type $B$ and $r-1,r$ in type $D$.
For the remaining indices $i,j$, the Cartan matrices give
\[
 \langle\omega_i,\omega_j\rangle=\min\{i,j\},\qquad
 \langle\omega_i,\omega_s\rangle=\frac i2,\qquad
 \langle\omega_s,\omega_t\rangle=
 \begin{cases}
 r/4,&s=t,\\
 (r-2)/4,&s\ne t.
 \end{cases}
\]
In terms of the row lengths, we obtain
\begin{equation}\label{BDh}
 h_{\hat{\lambda}}=\frac{1}{2(k+N-2)}
        \sum_{i=1}^r l_i(l_i+N-2i).
\end{equation}
Here $N=2r+1$ or $2r$, respectively. In type $D$ the coefficient
of $l_r$ in the linear part is zero, so the sign of the last row
does not affect the conformal weight.

\begin{lemm}\label{Bbraid}
Let $\g=B_r$ or $D_r$. For $k\geq1$ and $\lambda\in P_+^k$, we have
\[
 \beta_{\hat{\lambda},\hat{k\omega_1}}\circ
 \beta_{\hat{k\omega_1},\hat{\lambda}}
 =\begin{cases}
 \id_{\hat{k\omega_1}\htens\hat{\lambda}},
   &\text{if the diagram has no half column},\\
 -\id_{\hat{k\omega_1}\htens\hat{\lambda}},
   &\text{if the diagram has a half column}.
 \end{cases}
\]
In particular, for type $B$ the double braiding is the identity
if and only if $\phi(\hat{\lambda})=\col(\lambda)\equiv0\pmod2$.
\end{lemm}
\begin{proof}
By Lemma~\ref{onebox}, multiplying $[k]$ by one box gives
$\widehat{(k-1)\omega_1}$, since $[k+1]$ and $[k,1]$ have
level $k+1$. It follows that
\[
 h_{\hat{k\omega_1}}+h_{\hat{\omega_1}}
    -h_{\widehat{(k-1)\omega_1}}
 =\frac{2k+2(N-2)}{2(k+N-2)}=1.
\]
Thus the double braiding with $\hat{\omega_1}$ is the identity.

Next, multiply $[k]$ by a half column. The last $r-1$ rows
must have length $\frac12$. We shorten the first row by
$\frac12$, since lengthening it gives level $k+1$. In type
$D$ the parity condition in Lemma~\ref{BDspin} then gives
the sign opposite to that of the half column. Thus
\[
 \begin{array}{ll}
 B_r,&\hat{k\omega_1}\htens\hat{\omega_r}
       =\widehat{(k-1)\omega_1+\omega_r},\\
 D_r,&\hat{k\omega_1}\htens\hat{\omega_r}
       =\widehat{(k-1)\omega_1+\omega_{r-1}},\\
     &\hat{k\omega_1}\htens\hat{\omega_{r-1}}
       =\widehat{(k-1)\omega_1+\omega_r}.
 \end{array}
\]
In either type the change in the length of the first row from
$\frac12$ to $k-\frac12$ gives
\[
 h_{\hat{k\omega_1}\htens\hat{\omega_s}}-h_{\hat{\omega_s}}
 =\frac{(k-\frac12)^2-\frac14+(N-2)(k-1)}{2(k+N-2)}
 =\frac{k-1}{2}.
\]
As
$h_{\hat{k\omega_1}}=k/2$, the double braiding with a half
column is minus the identity by \eqref{balall}. Lemmas~\ref{BDpower} and \ref{scalar} now give the assertion for every
$\hat{\lambda}$.
\end{proof}

\begin{theo}\label{Bthm}
For $k\geq3$, there are precisely two proper nontrivial premodular
subcategories in $\mathcal{C}_{\hat{B}^{(1)}_{r},k}$,
\[
 \langle\hat{k\omega_1}\rangle\quad\text{and}\quad\langle\hat{v_0}\rangle.
\]
They are centralizers of each other. Neither of them is modular.
In particular, $\mathcal{C}_{\hat{B}^{(1)}_{r},k}$ is prime.
\end{theo}
\begin{proof}
By Proposition~\ref{Bprop} and the fusion rules of simple currents,
the two subcategories are precisely $\mathfrak{sc}$ and $\mathcal B_0$.
By Lemma~\ref{Bbraid},
$\operatorname{Cent}_{\mathcal{C}_{\hat{B}^{(1)}_{r},k}}(\langle\hat{k\omega_1}\rangle)=\langle\hat{v_0}\rangle$.
Conversely $\operatorname{Cent}_{\mathcal{C}_{\hat{B}^{(1)}_{r},k}}(\langle\hat{v_0}\rangle)=\langle\hat{k\omega_1}\rangle$
by \cite{Mu}. Since
$\phi(\hat{k\omega_1})=0$, we have
$\mathfrak{sc}\subseteq\mathcal B_0$. In particular,
\[
 \mathcal Z_2(\mathfrak{sc})=\mathfrak{sc}=\mathcal Z_2(\mathcal B_0).
\]
This proves the theorem.
\end{proof}

\subsection{Affine type D}\label{sec:D}

We use the notation of type $B$. By Lemma~\ref{sc}, for $k\geq2$
the simple currents in $\mathcal{C}_{\hat{D}^{(1)}_{r},k}$ are
\[
 \zero,\quad \hat{k\omega_1},\quad \hat{k\omega_{r-1}},
       \quad \hat{k\omega_r}.
\]
For $k=1$ these are all the simple objects and they are simple
currents by \cite{Li}. For any $k$, the inverse of a simple current
is its dual. In particular $\hat{k\omega_1}$ has order two.
The last two simple currents are self-dual for even $r$ and dual
to each other for odd $r$. In the latter case both have order
four. It follows that
\[
 \hat{k\omega_1}^{\,2}=\zero,\qquad
 \hat{k\omega_1}\htens\hat{k\omega_r}=\hat{k\omega_{r-1}},\qquad
 \hat{k\omega_r}^{\,2}=
 \begin{cases}
  \hat{k\omega_1},&r\text{ is odd},\\
  \zero,&r\text{ is even}.
 \end{cases}
\]
Hence, if $r$ is odd,
\[
 \mathfrak{sc}=\langle\hat{k\omega_r}\rangle,\qquad
 \Irr\mathfrak{sc}\cong\Z_4\cong Z(\Spin(2r)).
\]
If $r$ is even,
\[
 \mathfrak{sc}=\langle\hat{k\omega_{r-1}},\hat{k\omega_r}\rangle,\qquad
 \Irr\mathfrak{sc}\cong\Z_2\times\Z_2\cong Z(\Spin(2r)).
\]
It remains to determine all the premodular subcategories which
contain at least one simple object that is not a simple current.

\begin{lemm}\label{D0}
For $k\geq2$, $\mathcal B_0=\langle\hat{\omega_2}\rangle$.
For $k\geq3$, if $\mathcal B\in\mathcal P$, then
\[
 \mathcal B_0=\langle\hat{\omega_2}\rangle=\langle\hat{2\omega_1}\rangle
                 \subseteq\mathcal B.
\]
\end{lemm}
\begin{proof}
Let $\phi(\hat{\lambda})=0$. By \eqref{colors},
$\lambda_{r-1}+\lambda_r$ is even. Thus the Young diagram
of $\lambda$ has no half column. By Lemma~\ref{BDpower},
$\hat{\lambda}<\hat{\omega_1}^{\,l_1+\cdots+l_r}$ for either
sign of the diagram. Since $\phi(\hat{\omega_1})$ has order
two, Lemma~\ref{color}~(\ref{part.color.1}) gives $l_1+\cdots+l_r=2m$ for some
$m\geq0$. Hence
\[
 \hat{\lambda}<\hat{\omega_1}^{\,2m}
    =(\zero\oplus\hat{\omega_2}\oplus\hat{2\omega_1})^m
                            \in\langle\hat{\omega_2}\rangle
\]
by Lemma~\ref{twobox}. Conversely $\phi(\hat{\omega_2})=0$.
This proves the first assertion.

Now let $k\geq3$. For any simple object $\hat{\mu}\in\mathcal B$
which is not a simple current, either $\hat{\omega_2}$ or
$\hat{2\omega_1}$ occurs in $\hat{\mu}\hat{\mu}^*$ by
\eqref{BDhom}. Hence both belong to $\mathcal B$ by
Lemma~\ref{twobox}, as desired.
\end{proof}

\begin{prop}\label{Dprop}
For $k\geq3$, $\Phi$ gives a one-to-one correspondence
\[
 \left\{\begin{array}{c}
   \text{Subgroups of}\\
   Z(\Spin(2r))
 \end{array}\right\}
 \longleftrightarrow
 \left\{\begin{array}{c}
   \text{Premodular subcategories of }\mathcal{C}_{\hat{D}^{(1)}_{r},k}\\
   \text{containing a simple object}\\
   \text{which is not a simple current}
 \end{array}\right\}.
\]
\end{prop}
\begin{proof}
By Lemma~\ref{D0}, every member of $\mathcal P$ contains
$\mathcal B_0=\langle\hat{\omega_2}\rangle$. Since $\hat{\omega_2}$
is not a simple current, Lemma~\ref{commonphi}~(\ref{part.commonphi.2})
applies. In particular,
$\langle\hat{\omega_2}\rangle$ corresponds to the trivial
subgroup and $\langle\hat{\omega_1}\rangle$ to
$\langle\col(\omega_1)\rangle$. If $r$ is even,
$\langle\hat{\omega_{r-1}}\rangle$ and $\langle\hat{\omega_r}\rangle$
correspond to $\langle(1,0)\rangle$ and $\langle(0,1)\rangle$,
respectively.
\end{proof}

We next calculate the double braiding of $\hat{k\omega_{r-1}}$
and $\hat{k\omega_r}$ with one box and the dual half column.

\begin{lemm}\label{Dweight}
For $k\geq1$ and $i=r-1,r$, we have
\[
 \begin{aligned}
  \beta_{\hat{\omega_1},\hat{k\omega_i}}\circ
       \beta_{\hat{k\omega_i},\hat{\omega_1}}
     &=-\id_{\hat{k\omega_i}\htens\hat{\omega_1}},\\
  \beta_{\hat{\omega_i}^{\,*},\hat{k\omega_i}}\circ
       \beta_{\hat{k\omega_i},\hat{\omega_i}^{\,*}}
     &=\exp\left(-\frac{2\pi\mathrm i r}{4}\right)
                       \id_{\hat{k\omega_i}\htens\hat{\omega_i}^{\,*}}.
 \end{aligned}
\]
\end{lemm}
\begin{proof}
The diagrams of $k\omega_{r-1}$ and $k\omega_r$ are rectangles
of height $r$ and width $k/2$ with opposite signs. In the
fusion product with one box the only operation is to shorten
the last row, or to change its sign if $k=1$. Thus
\[
 \begin{aligned}
 \hat{k\omega_{r-1}}\htens\hat{\omega_1}
     &=\widehat{(k-1)\omega_{r-1}+\omega_r},\\
 \hat{k\omega_r}\htens\hat{\omega_1}
     &=\widehat{(k-1)\omega_r+\omega_{r-1}}.
 \end{aligned}
\]
By \eqref{BDh} the last square in the numerator changes from
$k^2/4$ to $(k/2-1)^2$. Consequently
\[
 h_{\hat{k\omega_i}}+h_{\hat{\omega_1}}
        -h_{\hat{k\omega_i}\htens\hat{\omega_1}}
       =\frac{k-1+2r-1}{2(k+2r-2)}=\frac12.
\]
The balance equation \eqref{balall} proves the first equality.

Next, multiply the rectangle by the dual half column. To shorten
all the rows by $\frac12$ we use $r$ minus signs if $i=r$ and
$r-1$ minus signs if $i=r-1$. By duality in Section~\hyperlink{duality}{\ref*{sec:finite}} this is
precisely the parity required for $\omega_i^*$ in Lemma~\ref{BDspin}. Any other choice lengthens a positive even
number of rows. In a legal diagram the first two
rows must then have length $(k+1)/2$. These diagrams have
level $k+1$ and are omitted. Hence
\[
 \hat{k\omega_i}\htens\hat{\omega_i}^{\,*}=\widehat{(k-1)\omega_i}.
\]
By \eqref{BDh}, $h_{\hat{t\omega_i}}=rt(t+2r-2)/(8(k+2r-2))$
for $0\leq t\leq k$. Since $h_{\hat{\omega_i}^{\,*}}=h_{\hat{\omega_i}}$,
\[
 h_{\hat{k\omega_i}}+h_{\hat{\omega_i}^{\,*}}
                  -h_{\widehat{(k-1)\omega_i}}
 =\frac{r(2k+4r-4)}{8(k+2r-2)}=\frac r4 .
\]
The second equality follows again from the balance equation \eqref{balall}.
\end{proof}

\begin{lemm}\label{Dcolor}
Let $k\geq1$, $\lambda\in P_+^k$ and $i=1,r-1,r$. Then
$\beta_{\hat{\lambda},\hat{k\omega_i}}\circ
\beta_{\hat{k\omega_i},\hat{\lambda}}=
\id_{\hat{k\omega_i}\htens\hat{\lambda}}$
if and only if the corresponding condition in the following table
holds. For even $r$ we write $\phi(\hat{\lambda})=(p,q)$.
\[
 \begin{array}{|c|c|c|c|}
 \hline
 i&r\ {\rm odd}&r\equiv0\pmod4&r\equiv2\pmod4\\
 \hline
 1&\phi(\hat{\lambda})\equiv0\pmod2&p+q=0&p+q=0\\
 \hline
 r-1&\phi(\hat{\lambda})=0&q=0&p=0\\
 \hline
 r&\phi(\hat{\lambda})=0&p=0&q=0\\
 \hline
 \end{array}
\]
\end{lemm}
\begin{proof}
The first row follows from Lemma~\ref{Bbraid}, since a diagram
has no half column precisely when $\lambda_{r-1}+\lambda_r$
is even.

For $i=r-1,r$, by Lemmas~\ref{scalar} and \ref{Dweight}, the
double braiding of $\hat{k\omega_i}$ with each simple summand
of an even power of $\hat{\omega_1}$ is the identity. By the proof
of Lemma~\ref{D0} this includes every simple object of color $0$.
For $k=1$ the only such object is $\zero$. If
$\phi(\hat{\lambda})=\phi(\hat{\mu})$, every simple summand of
$\hat{\lambda}\htens\hat{\mu}^*$ has color $0$. Hence the double
braiding of $\hat{k\omega_i}$ with $\hat{\lambda}$ and with
$\hat{\mu}$ acts by the same scalar. By Lemma~\ref{scalar}
these scalars give a character of the group of colors.

If $r$ is odd, the color of $\hat{\omega_i}^{\,*}$ generates
$\Z_4$. By Lemma~\ref{Dweight} its image is a primitive fourth
root of unity. Thus the kernel is trivial.

If $r$ is even, $\hat{\omega_{r-1}}$ and $\hat{\omega_r}$ are
self-dual and have colors $(1,0)$ and $(0,1)$, respectively.
Their sum in the group of colors is $(1,1)=\phi(\hat{\omega_1})$.
By Lemma~\ref{Dweight}, the double braiding of $\hat{k\omega_i}$
with $\hat{\omega_i}$ acts as $(-1)^{r/2}$ and that with
$\hat{\omega_1}$ acts as $-1$. Hence for $4\mid r$ the double
braidings of $\hat{k\omega_{r-1}}$ and $\hat{k\omega_r}$ with
$\hat{\lambda}$ act as $(-1)^q$ and $(-1)^p$, respectively.
For $r\equiv2\pmod4$ the order is reversed. This proves the lemma.
\end{proof}

\begin{prop}\label{Dcentral}
For $k\geq3$, taking centralizers gives a one-to-one correspondence
\[
 \left\{\begin{array}{c}
   \text{Premodular subcategories}\\
   \text{of }\mathfrak{sc}
 \end{array}\right\}
 \longleftrightarrow
 \left\{\begin{array}{c}
   \text{Premodular subcategories of }\mathcal{C}_{\hat{D}^{(1)}_{r},k}\\
   \text{containing a simple object}\\
   \text{which is not a simple current}
 \end{array}\right\}.
\]
\begin{enumerate}
\item\label{part.Dcentral.1} For any $r$ we have
\[
 \begin{aligned}
 \operatorname{Cent}_{\mathcal{C}_{\hat{D}^{(1)}_{r},k}}(\langle\zero\rangle)&=\mathcal{C}_{\hat{D}^{(1)}_{r},k},\qquad
 \operatorname{Cent}_{\mathcal{C}_{\hat{D}^{(1)}_{r},k}}(\mathfrak{sc})=\langle\hat{\omega_2}\rangle,\\
 \operatorname{Cent}_{\mathcal{C}_{\hat{D}^{(1)}_{r},k}}(\langle\hat{k\omega_1}\rangle)&=\langle\hat{\omega_1}\rangle.
 \end{aligned}
\]

\item\label{part.Dcentral.2} If $r$ is even, we also have
\[
 \begin{array}{c|cc}
  &\operatorname{Cent}_{\mathcal{C}_{\hat{D}^{(1)}_{r},k}}(\langle\hat{k\omega_{r-1}}\rangle)
  &\operatorname{Cent}_{\mathcal{C}_{\hat{D}^{(1)}_{r},k}}(\langle\hat{k\omega_r}\rangle)\\ \hline
  r\equiv0\pmod4&\langle\hat{\omega_{r-1}}\rangle&\langle\hat{\omega_r}\rangle\\
  r\equiv2\pmod4&\langle\hat{\omega_r}\rangle&\langle\hat{\omega_{r-1}}\rangle
 \end{array}
\]

\item\label{part.Dcentral.3} The correspondence is order-reversing. The two
collections are disjoint.
\end{enumerate}
\end{prop}
\begin{proof}
By Lemma~\ref{BDpower}, the simple objects of
$\langle\hat{\omega_1}\rangle$ are precisely the modules without
a half column. Their colors are $0,2$ if $r$ is odd and
$(0,0),(1,1)$ if $r$ is even.

Thus the first row
of the table in Lemma~\ref{Dcolor} gives
$\operatorname{Cent}_{\mathcal{C}_{\hat{D}^{(1)}_{r},k}}(\langle\hat{k\omega_1}\rangle)=\langle\hat{\omega_1}\rangle$.
Requiring all three conditions gives
$\operatorname{Cent}_{\mathcal{C}_{\hat{D}^{(1)}_{r},k}}(\mathfrak{sc})=\mathcal B_0=\langle\hat{\omega_2}\rangle$.
The last two rows and Proposition~\ref{Dprop} give (\ref{part.Dcentral.2}). Now the desired correspondence
follows from \eqref{correspondence} and Lemma~\ref{D0}.
The last assertion follows from the definition of $\mathcal P$.
\end{proof}

\begin{theo}\label{Dthm}%
Let $k\geq3$. We count only proper nontrivial subcategories.
\begin{enumerate}
\item\label{part.Dthm.1} If $r$ is odd, there are four premodular subcategories
in $\mathcal{C}_{\hat{D}^{(1)}_{r},k}$,
\[
 \langle\hat{k\omega_1}\rangle,\quad \mathfrak{sc},\quad
 \langle\hat{\omega_1}\rangle,\quad\langle\hat{\omega_2}\rangle.
\]
If $r$ is even, there are eight premodular subcategories. The other
four are
\[
 \langle\hat{k\omega_{r-1}}\rangle,\quad\langle\hat{k\omega_r}\rangle,\quad
 \langle\hat{\omega_{r-1}}\rangle,\quad\langle\hat{\omega_r}\rangle.
\]

\item\label{part.Dthm.2} The number of sub-MTCs in $\mathcal{C}_{\hat{D}^{(1)}_{r},k}$ is
\[
 \begin{cases}
 0,& k\text{ is even},\\
 2,& k\text{ is odd and }r\not\equiv 2\pmod 4,\\
 6,& k\text{ is odd and }r\equiv2\pmod4.
 \end{cases}
\]

\item\label{part.Dthm.3} If $k$ is even, $\mathcal{C}_{\hat{D}^{(1)}_{r},k}$ is prime. If $k$ is
odd and $r\not\equiv2\pmod4$, the prime decomposition is
\[
 \mathcal{C}_{\hat{D}^{(1)}_{r},k}\cong\langle\hat{\omega_2}\rangle\boxtimes\mathfrak{sc}.
\]
If $k$ is odd and $r\equiv2\pmod4$, the prime decomposition is
\[
 \mathcal{C}_{\hat{D}^{(1)}_{r},k}\cong\langle\hat{\omega_2}\rangle\boxtimes
       \langle\hat{k\omega_{r-1}}\rangle\boxtimes\langle\hat{k\omega_r}\rangle.
\]
\end{enumerate}
\end{theo}
\begin{proof}
(\ref{part.Dthm.1}) follows directly from Proposition~\ref{Dcentral} by excluding
$\langle\zero\rangle$ and $\mathcal{C}_{\hat{D}^{(1)}_{r},k}$.

By \cite{Mu}, to determine the modular subcategories it suffices to
consider the non-degeneracy of the subcategories of $\mathfrak{sc}$.
We first consider $\langle\hat{k\omega_1}\rangle$. Since
\[
 h_{\hat{k\omega_1}}=\frac k2,\qquad
 h_{\hat{k\omega_{r-1}}}=h_{\hat{k\omega_r}}=\frac{kr}{8},
\]
$2h_{\hat{k\omega_1}}=k\in\Z$. Thus
$\langle\hat{k\omega_1}\rangle$ is always degenerate.

\emph{Case 1.} $k$ is even.
The Young diagrams of all the simple currents have no half column.
Hence by Lemma~\ref{Bbraid},
$\hat{k\omega_1}\in\mathcal Z_2(\mathfrak{sc})$. If $r$ is odd, every
nontrivial subgroup of $\Irr\mathfrak{sc}$ contains $\hat{k\omega_1}$.
If $r$ is even, the two remaining simple currents are of order
two and $2h_{\hat{k\omega_{r-1}}}=2h_{\hat{k\omega_r}}=kr/4\in\Z$.
Hence no nontrivial subcategory of $\mathfrak{sc}$ is modular and $\mathcal{C}_{\hat{D}^{(1)}_{r},k}$
is prime.

\jumpmark{Dthm.Case2}\emph{Case 2.} $k$ is odd.
Since multiplication by $k$ is bijective on $Z(\Spin(2r))$,
the four colors $\phi(\hat{k\omega_i})=k\col(\omega_i)$,
$i=0,1,r-1,r$, are distinct. By Proposition~\ref{Dcentral},
\[
 \mathcal Z_2(\mathfrak{sc})=\mathfrak{sc}\cap\mathcal B_0=\langle\zero\rangle.
\]
Hence both $\mathfrak{sc}$ and $\mathcal B_0$ are modular and
\[
 \mathcal{C}_{\hat{D}^{(1)}_{r},k}\cong\mathcal B_0\boxtimes\mathfrak{sc}.
\]
Since $\mathcal B_0$ contains no simple current other than $\zero$,
any nontrivial premodular subcategory of $\mathcal B_0$ contains
$\mathcal B_0$ by Lemma~\ref{D0}. Thus $\mathcal B_0$ is prime.

If $r$ is odd, $\langle\hat{k\omega_1}\rangle$ is the only proper
nontrivial subcategory of $\mathfrak{sc}$. Hence $\mathfrak{sc}$ is prime. If $r$
is even, $\langle\hat{k\omega_{r-1}}\rangle$ and $\langle\hat{k\omega_r}\rangle$
are modular if and only if $kr/4\notin\Z$, i.e.,
$r\equiv2\pmod4$. Thus $\mathfrak{sc}$ is also prime for $4\mid r$.

For $r\equiv2\pmod4$, since
$\hat{k\omega_{r-1}}\htens\hat{k\omega_r}=\hat{k\omega_1}$, we have
\[
 h_{\hat{k\omega_{r-1}}}+h_{\hat{k\omega_r}}-h_{\hat{k\omega_1}}
       =\frac{k(r-2)}4\in\Z.
\]
Therefore the two modular subcategories are centralizers of each
other in $\mathfrak{sc}$. Both are prime and
\[
 \mathfrak{sc}\cong\langle\hat{k\omega_{r-1}}\rangle\boxtimes\langle\hat{k\omega_r}\rangle.
\]
The twists of their nontrivial simple objects are both
$\exp(\pi\mathrm i kr/4)$. In this case the six sub-MTCs are
\[
 \mathfrak{sc},\quad \langle\hat{\omega_2}\rangle,\quad
 \langle\hat{k\omega_{r-1}}\rangle,\quad\langle\hat{k\omega_r}\rangle,\quad
 \langle\hat{\omega_{r-1}}\rangle,\quad\langle\hat{\omega_r}\rangle.
\]
In the other two cases of odd $k$ only $\mathfrak{sc}$ and
$\langle\hat{\omega_2}\rangle$ are modular. Thus (\ref{part.Dthm.2}) and (\ref{part.Dthm.3}) hold.
\end{proof}

\begin{exa}\label{Dexample}
Let $r=6$ and $k=3$. The prime decomposition is
\[
 \mathcal C_{\hat D_6^{(1)},3}\cong
 \langle\hat{\omega_2}\rangle\boxtimes\langle\hat{3\omega_5}\rangle
                    \boxtimes\langle\hat{3\omega_6}\rangle.
\]
In particular,
\[
 \begin{aligned}
 \operatorname{Cent}_{\mathcal C_{\hat D_6^{(1)},3}}(\langle\hat{3\omega_5}\rangle)
 &=\langle\hat{\omega_6}\rangle\cong\langle\hat{\omega_2}\rangle\boxtimes\langle\hat{3\omega_6}\rangle,\\
 \operatorname{Cent}_{\mathcal C_{\hat D_6^{(1)},3}}(\langle\hat{3\omega_6}\rangle)
 &=\langle\hat{\omega_5}\rangle\cong\langle\hat{\omega_2}\rangle\boxtimes\langle\hat{3\omega_5}\rangle.
 \end{aligned}
\]
\end{exa}

\subsection{Affine types B and D at level two}\label{sec:BDtwo}

In this subsection $k=2$ and $N=2r+1$ for $\g=B_r$,
$N=2r$ for $\g=D_r$. By Lemmas~\ref{B0}, \ref{Bbraid},
\ref{D0} and \ref{Dcolor} we still have
\begin{equation}\label{neutral}
 \mathcal B_0=\langle\hat{v_0}\rangle=\langle\hat{\omega_1}^{\,2}\rangle=\operatorname{Cent}_{\mathcal{C}_{\widehat{\mathfrak{g}},k}}(\mathfrak{sc}).
\end{equation}
By Lemma~\ref{twobox},
$\langle\hat{2\omega_1}\rangle\subsetneqq\langle\hat{v_0}\rangle$.
Since $l_1+l_2\leq2$, the only diagrams without a half column
are the empty diagram, the two-box row and the columns.

For $1\leq i<j$ and $i+j\leq r-2$, Lemma~\ref{column} below gives
$\hat{\omega_i}\htens\hat{\omega_j}=\hat{\omega_{j-i}}\oplus\hat{\omega_{i+j}}$.
For $i=j=1$, \eqref{oneboxsquare} gives
\[
 \hat{\omega_1}^{\,2}
 =\underbrace{\zero\oplus\hat{2\omega_1}}_{1-1=0}
  \oplus\underbrace{\widehat{[1^2]}}_{1+1=2}.
\]
Thus the entry at $0$ is $\zero\oplus\hat{2\omega_1}$, while
the empty diagram $[0]$ still represents $\zero$.

\begin{lemm}\label{column}
For $k=2$ consider the following table.
\[
 \begin{array}{c|cc}
 \text{Height} & B_r & D_r\\ \hline
 0 & \zero\oplus\hat{2\omega_1} & \zero\oplus\hat{2\omega_1}\\
 j\ (1\leq j\leq r-2) & \hat{\omega_j} & \hat{\omega_j}\\
 r-1 & \hat{\omega_{r-1}} & \widehat{\omega_{r-1}+\omega_r}\\
 r & \hat{2\omega_r} & \hat{2\omega_{r-1}}\oplus\hat{2\omega_r}
 \end{array}
\]
For $0\leq i,j\leq r$, the fusion product of the entries at $i$ and $j$
is the direct sum of the entries at $|i-j|$ and $i+j$. If $i+j>r$,
replace it by $N-i-j$. Equal heights are counted twice.
In type $D$ the two signs at height $r$ are taken together on both sides.
\end{lemm}
\begin{proof}
First let $i=1$. By the proof of Lemma~\ref{twobox},
$\hat{2\omega_1}^{\,2}=\zero$ and
$\hat{2\omega_1}\htens\hat{\omega_1}=\hat{\omega_1}$.
Hence the entry at $0$ gives two copies of $\hat{\omega_1}$.
At height $1$ we have \eqref{oneboxsquare}.
For $2\leq j<r$, adding a box to the first row gives level three.
Hence, by Lemma~\ref{onebox}, we can only add or delete a box at the bottom,
taking both signs at height $r$ in type $D$. At $j=r$ we may
delete a box or retain the column in type $B$, while in type $D$
each signed column gives just the column of height $r-1$.
Thus the two heights are $r-1$ and $N-(r+1)$.

Multiplication by $\hat{2\omega_1}$ fixes the entries at $0$ and $1$.
If it fixes those at $j-1$ and $j$, the one box rule at $j$ and
cancellation show that it fixes the entry at $j+1$. In type $D$
it fixes the sum at $r$ but neither simple current, so it interchanges them.
Thus the entry at $0$ gives two copies of the other factor.

Read heights modulo $N$ up to sign. The one box rule gives
$t\pm1$ at height $t$, even at $0$ and $r$, and $-t\pm1=-(t\mp1)$.
Suppose the rule holds for $i-1$ and $i$, where $1\leq i<r$. Multiplying the entries
at $j-i$ and $j+i$ by one box gives the four heights
\[
 \underbrace{j-(i+1),\quad j+(i+1)}_{(i+1,\,j)}
 \qquad
 \underbrace{j-(i-1),\quad j+(i-1)}_{(i-1,\,j)}.
\]
By associativity we may first multiply the column of height $i$
by one box. The product for $(i-1,j)$ accounts for the last two
heights. Cancelling it gives the rule for $(i+1,j)$.
\end{proof}

For $i=2$ and $j=3$ the two column heights are $j-i=1$ and $i+j=5$.
When $i+j\leq r-2$, these correspond to $\omega_{j-i}$ and
$\omega_{i+j}$, respectively. In $B_4$ we replace
$5$ by $9-5=4$, while in $D_5$ we take both signs. Thus
\[
 \hat{\omega_2}\htens\hat{\omega_3}=
 \begin{cases}
 \hat{\omega_1}\oplus\hat{2\omega_4},& B_4,\\
 \hat{\omega_1}\oplus\hat{2\omega_4}\oplus\hat{2\omega_5},& D_5.
 \end{cases}
\]

In the following graphs we join $X$ and $Y$ if and only if
$Y<\hat{\omega_1}\htens X$. In $B_4$ this gives
$\hat{2\omega_4}<\hat{\omega_1}\htens\hat{2\omega_4}$
by Lemma~\ref{onebox}~(\hyperlink{part.onebox.1}{1}).

All products $\hat{\omega_i}\htens\hat{\omega_j}$ with
$1\leq i,j\leq3$ can be read off from these graphs.
For example, in $B_4$, the endpoints of the two-step walks from
$\hat{\omega_3}$ give the summands of
$\hat{\omega_1}^{\,2}\htens\hat{\omega_3}$. The two walks returning
to $\hat{\omega_3}$ via heights $2$ and $4$ account for
$(\zero\oplus\hat{2\omega_1})\htens\hat{\omega_3}$.
By \eqref{oneboxsquare} the remaining walks give precisely the
summands of $\hat{\omega_2}\htens\hat{\omega_3}$ above.

\begin{center}
\begin{tikzpicture}[x=1mm,y=1mm]
\foreach \offset/\type in {0/B_4,-25/D_5}{
 \begin{scope}[shift={(0,\offset)}]
  \node[anchor=east] at (0,0) {$\type$};
  \node (unit) at (15,5.8) {$\zero$};
  \node (jv) at (15,-5.8) {$\hat{2\omega_1}$};
  \draw (unit) -- (34,0) -- (jv);
  \draw (34,0) -- (100,0);
  \foreach \j in {1,2,3,4}{
    \begin{scope}[shift={({12+22*\j},0)}]
    \foreach \idx in {1,...,\j}{
      \draw[fill=white] (-1.65,{1.65*\j-3.3*\idx}) rectangle
                           (1.65,{1.65*\j-3.3*\idx+3.3});
    }
    \ifnum\j<4
      \node at (0,-10.5) {$\hat{\omega_{\j}}$};
    \else
      \ifnum\offset=0
        \node at (0,-10.5) {$\hat{2\omega_4}$};
      \else
        \node at (0,-10.5) {$\widehat{\omega_4+\omega_5}$};
      \fi
    \fi
    \end{scope}
  }
 \end{scope}
}
\draw (101.65,1.65) .. controls (114,13) and (114,-13) .. (101.65,-1.65);
\node (js) at (114,-19.2) {$\hat{2\omega_4}$};
\node (jc) at (114,-30.8) {$\hat{2\omega_5}$};
\draw (js)--(101.65,-25)--(jc);
\end{tikzpicture}
\end{center}

\begin{lemm}\label{half}
If $\mathcal B\in\mathcal P$ contains a simple object
$\hat{\mu}$ whose Young diagram has a half column, then
$\mathcal B_0\subseteq\mathcal B$ and
\[
 \mathcal B=\langle\hat{\lambda}\mid
                   \phi(\hat{\lambda})\in\Phi(\mathcal B)\rangle.
\]
\end{lemm}
\begin{proof}
Since $l_1+l_2\leq2$, a diagram with a half column has at most
one full box, necessarily in the first row. In
$\hat{2\omega_1}\htens\hat{\omega_s}$, where $\omega_s$ is a half
column, Lemma~\ref{BDspin} gives just the diagram with this box.
Indeed, the first row has length $\frac32$ and the others have
length $\frac12$. In type $D$ the two choices of $s$ give
opposite signs. Hence $\hat{\mu}$ is either $\hat{\omega_s}$ or
$\hat{2\omega_1}\htens\hat{\omega_s}$ for some $s$. Since
$\hat{2\omega_1}^{\,2}=\zero$ by the proof of Lemma~\ref{twobox},
\[
 \hat{\mu}\htens\hat{\mu}^*=\hat{\omega_s}\htens\hat{\omega_s}^*.
\]
In the latter product take the signs giving the empty diagram
in Lemma~\ref{BDspin}. Changing the minus signs in the first
two rows to plus signs gives $[1^2]$ and preserves the parity
in type $D$. Thus $\hat{v_0}<\hat{\mu}\htens\hat{\mu}^*$.
The assertions follow from \eqref{neutral} and Lemma~\ref{commonphi}~(\ref{part.commonphi.1}).
\end{proof}

\begin{prop}\label{level2prop}
Let $k=2$ and let $d(n)$ denote the number of positive divisors of $n$.
Denote by $\mathcal P$ the set of premodular subcategories containing
a simple object which is not a simple current.
\begin{enumerate}
\item\label{part.level2prop.1} For type $B$, $\mathcal P$ consists of
\[
 \langle\hat{\omega_d}\rangle\quad(d\mid 2r+1,\ d<2r+1),\qquad
 \mathcal C_{\hat B_r^{(1)},2}.
\]
There are $d(2r+1)$ proper nontrivial premodular subcategories in
$\mathcal C_{\hat B_r^{(1)},2}$.

\item\label{part.level2prop.2} For type $D$ with $r$ odd, $\mathcal P$ consists of
\[
 \langle\hat{\omega_d}\rangle\quad(d\mid 2r,\ d<r),\qquad
 \mathcal C_{\hat D_r^{(1)},2}.
\]
For even $r$ we have two more members of $\mathcal P$,
$\langle\hat{\omega_{r-1}}\rangle$ and $\langle\hat{\omega_r}\rangle$.
The number of proper nontrivial premodular subcategories in
$\mathcal C_{\hat D_r^{(1)},2}$ is $d(2r)$ if $r$ is odd and
$d(2r)+4$ if $r$ is even.

\item\label{part.level2prop.3} $\Phi$ is onto. It is one-to-one if and only if
$2r+1$ is a prime for type $B$, and if and only if $r=4$ or $r$
is an odd prime for type $D$.
\end{enumerate}
\end{prop}
\begin{proof}
\emph{Case 1.} The diagrams of all simple objects of
$\mathcal B\in\mathcal P$ have no half column.
Choose a column in $\mathcal B$ which is not a simple current.
By Lemma~\ref{column} its square contains $\hat{2\omega_1}$.
In type $D$ the two signed columns belong to $\mathcal B$
together, since $\hat{2\omega_1}$ interchanges them.

For each column of height $j$ in $\mathcal B$, take the residues
$j,-j$ modulo $N$. Together with $0$ these form a subgroup of
$\Z_N$ by Lemma~\ref{column}. Let $d$ be the least positive integer
whose residue lies in this subgroup. Then $d\mid N$ and $d<N/2$, since
the subgroup contains the two distinct residues of a column
which is not a simple current. Thus $d\leq r-1$ in type $B$ and
$d\leq r-2$ in type $D$, as $r-1$ does not divide $2r$ for $r\geq4$.
The column of height $d$ is therefore $\hat{\omega_d}$.

Conversely, for each such divisor $d$, repeated multiplication
by $\hat{\omega_d}$ gives precisely the columns of heights
divisible by $d$, together with $\zero$ and $\hat{2\omega_1}$.
These objects are closed under duality and taking summands of
fusion products by Lemma~\ref{column}, since $d\mid N$ and at
height $r$ in type $D$ we take both signs. Hence
$\mathcal B=\langle\hat{\omega_d}\rangle$, and the divisor $d$ is unique.

\jumpmark{level2prop.Case2}\emph{Case 2.} Some simple object of $\mathcal B$ has a
half column. By Lemma~\ref{half}, $\mathcal B$ is determined by
its colors. In type $B$ the color of this object is $1$, and
in type $D$ of odd rank it is $1$ or $3$. In either case it
generates $Z(\mathfrak G)$, so $\mathcal B$ is the whole category.
For type $D$ of even rank the color is $(1,0)$ or $(0,1)$.
The two proper possibilities are
$\langle\hat{\omega_{r-1}}\rangle$ and $\langle\hat{\omega_r}\rangle$.

Consequently $|\mathcal P|$ is $d(2r+1)$ in type $B$,
$d(2r)-1$ in type $D$ with $r$ odd, and $d(2r)+1$ in type $D$
with $r$ even. Adding the subcategories of $\mathfrak{sc}$ and
excluding the trivial and the whole categories proves (\ref{part.level2prop.1}) and (\ref{part.level2prop.2}).

For (\ref{part.level2prop.3}), in type $B$ we have
$\langle\hat{\omega_1}\rangle=\mathcal B_0$. In type $D$,
$\langle\hat{\omega_2}\rangle=\mathcal B_0$ and
$\Phi(\langle\hat{\omega_1}\rangle)=\langle\col(\omega_1)\rangle$.
Together with Case~\hyperlink{level2prop.Case2}{2}, this gives every subgroup of $Z(\mathfrak G)$.
Comparing $|\mathcal P|$ with $|\mathcal G|$, we obtain
$d(2r+1)=2$ for type $B$ and $d(2r)=4$ for type $D$ as the
necessary and sufficient conditions for injectivity. An even
positive integer with four divisors is $8$ or twice an odd prime.
\end{proof}

\begin{exa}\label{B4}
In $\mathcal C_{\hat B_4^{(1)},2}$ we have $N=9$. Since
$9-(3+3)=3$, Lemma~\ref{column} and its proof give
\[
 \hat{\omega_3}^{\,2}=\zero\oplus\hat{2\omega_1}
                  \oplus\hat{\omega_3},\qquad
 \hat{2\omega_1}\htens\hat{\omega_3}=\hat{\omega_3}.
\]
It follows that
$\langle\hat{\omega_3}\rangle\subsetneqq\langle\hat{\omega_2}\rangle$,
since $\hat{\omega_2}$ generates all columns by $\gcd(2,9)=1$,
whereas $\hat{\omega_1}\notin\langle\hat{\omega_3}\rangle$. However,
\[
 \Phi(\langle\hat{\omega_3}\rangle)=\Phi(\langle\hat{\omega_2}\rangle)=0.
\]
\end{exa}

\begin{theo}\label{two}
Both $\mathcal C_{\hat B_r^{(1)},2}$ and
$\mathcal C_{\hat D_r^{(1)},2}$ are prime.
\end{theo}
\begin{proof}
By \eqref{BDhom} and Lemma~\ref{twobox}, every member of
$\mathcal P$ contains $\hat{2\omega_1}$. In type $B$ and in type
$D$ of even rank all simple currents have color $0$. In type $D$
of odd rank every nontrivial subgroup of $\Irr\mathfrak{sc}\cong\Z_4$
contains $\hat{2\omega_1}$ of color $0$. Thus by \eqref{neutral}
no nontrivial pointed subcategory is modular.

If $\mathcal B$ is a proper nontrivial modular subcategory, so is its
centralizer by \cite{Mu}. Thus both belong to $\mathcal P$ and
contain $\hat{2\omega_1}$, contrary to
\[
 \mathcal B\cap\operatorname{Cent}_{\mathcal{C}_{\widehat{\g},2}}(\mathcal B)
 =\mathcal Z_2(\mathcal B)=\langle\zero\rangle. \qedhere
\]
\end{proof}

\subsection{The case \texorpdfstring{$k=1$}{k=1}}\label{sec:one}

In types $A$ and $D$ all simple objects are simple currents.

\begin{lemm}\label{CBone}
\begin{enumerate}
\item\label{part.CBone.1} In type $C$ at level one let
$\mathfrak{sc}=\langle\hat{\omega_r}\rangle$. If $r=2$, the only proper nontrivial
premodular subcategory is $\mathfrak{sc}=\mathcal B_0$. If $r\geq3$,
there are precisely two, $\mathfrak{sc}$ and
$\mathcal B_0=\langle\hat{\omega_2}\rangle$.

\item\label{part.CBone.2} In type $B$ at level one the only proper nontrivial
premodular subcategory is $\mathfrak{sc}=\langle\hat{\omega_1}\rangle=\mathcal B_0$.
\end{enumerate}
\end{lemm}
\begin{proof}
In type $C$, by Lemma~\ref{Cbox} we have
\[
 \hat{\omega_1}^{\,2}=\zero\oplus\hat{\omega_2},\qquad
 \hat{\omega_{2a}}<\hat{\omega_1}^{\,2a}\quad(0\leq 2a\leq r).
\]
Since the columns of even length are precisely the simple objects
of color $0$, $\mathcal B_0=\langle\hat{\omega_2}\rangle$.
For any simple object $\hat{\mu}$ which is not a simple current,
Lemma~\ref{Cbox} and \eqref{hom} give $\hat{\omega_2}<\hat{\mu}\hat{\mu}^*$.
Thus every member of $\mathcal P$ contains $\mathcal B_0$.

In type $B$ the simple objects are $\zero,\hat{\omega_1},\hat{\omega_r}$.
By Lemma~\ref{BDspin}, $\hat{\omega_r}^{\,2}=\zero\oplus\hat{\omega_1}$
since only the empty diagram and one box are retained. Thus every
member of $\mathcal P$ again contains
$\mathcal B_0=\mathfrak{sc}=\langle\hat{\omega_1}\rangle$.

In both cases $\Irr\mathfrak{sc}\cong Z(\mathfrak G)\cong\Z_2$.
By Lemma~\ref{commonphi}~(\ref{part.commonphi.1}), each member of $\mathcal P$ is either
$\mathcal B_0$ or the whole category. In type $C$, $\mathcal B_0=\mathfrak{sc}$
if and only if $r=2$ by Lemma~\ref{Cbox}.
\end{proof}

\begin{theo}\label{one}
At level one the prime decompositions are as follows.
\begin{enumerate}
\item\label{part.one.1} In type $A_{r-1}$, write
$r=q_1^{b_1}\cdots q_s^{b_s}$ with $q_m$ distinct primes. Then
\[
 \mathcal C_{\hat A^{(1)}_{r-1},1}
 \cong \langle\hat{\omega_{r/q_1^{b_1}}}\rangle\boxtimes\cdots
                \boxtimes\langle\hat{\omega_{r/q_s^{b_s}}}\rangle.
\]

\item\label{part.one.2} $\mathcal C_{\hat C_r^{(1)},1}$ is prime if $r$
is even. If $r$ is odd, then
\[
 \mathcal C_{\hat C_r^{(1)},1}
 \cong\langle\hat{\omega_2}\rangle\boxtimes\langle\hat{\omega_r}\rangle.
\]

\item\label{part.one.3} $\mathcal C_{\hat B_r^{(1)},1}$ is prime.

\item\label{part.one.4} $\mathcal C_{\hat D_r^{(1)},1}$ is prime if $r$ is
odd or divisible by $4$. If $r\equiv2\pmod4$, then
\[
 \mathcal C_{\hat D_r^{(1)},1}\cong
 \langle\hat{\omega_{r-1}}\rangle\boxtimes\langle\hat{\omega_r}\rangle.
\]
\end{enumerate}
\end{theo}
\begin{proof}
In type $A$, by \eqref{Aact}, the $r$ simple objects
$\zero,\hat{\omega_1},\ldots,\hat{\omega_{r-1}}$ form a cyclic group
of order $r$. Thus every subcategory is of the form
$\langle\hat{\omega_i}\rangle$ with $i\mid r$. By \eqref{Aphase},
$\langle\hat{\omega_i}\rangle$ is modular precisely when
$\gcd(i,r/i)=1$. As in the proof of Theorem~\ref{Athm}, the
subgroups of orders $q_m^{b_m}$ give the prime factors. There is
no further factor since $\mathfrak{sc}$ is the entire category.

In types $C$ and $B$, $\operatorname{Cent}_{\mathcal C_{\widehat{\g},1}}(\mathfrak{sc})=\mathcal B_0$
by Lemmas~\ref{Cbraid} and \ref{Bbraid}. The nontrivial simple current
has color $r\pmod2$ in type $C$ and $0$ in type $B$. Thus
$\mathfrak{sc}$ and $\mathcal B_0$ are modular precisely in type $C$
with $r$ odd. In this case both are prime since they are the only
proper nontrivial subcategories by Lemma~\ref{CBone}. This proves
(\ref{part.one.2}) and (\ref{part.one.3}) by \cite{Mu}.

In type $D$ the four simple objects are
$\zero,\hat{\omega_1},\hat{\omega_{r-1}},\hat{\omega_r}$.
Thus $\mathfrak{sc}=\mathcal C_{\hat D_r^{(1)},1}$.
By Lemmas~\ref{Dweight} and~\ref{Dcolor}, the calculation for
$\mathfrak{sc}$ in Case~\hyperlink{Dthm.Case2}{2} of the proof of
Theorem~\ref{Dthm} also applies for $k=1$. This gives (\ref{part.one.4}).
\end{proof}

\section{Consequences}\label{sec:end}

Recall that $\mathcal P$ is the set of premodular subcategories of
$\mathcal C_{\widehat{\g},k}$ containing a simple object which is not
a simple current, and $\mathcal G$ is the set of all subgroups of
$Z(\mathfrak G)$.

\begin{theo}\label{summary}
\begin{enumerate}
\item\label{part.summary.1} For every positive integer $k$,
\[
 \Irr\mathfrak{sc}\cong Z(\mathfrak G),\qquad
 \operatorname{Cent}_{\mathcal C_{\widehat{\g},k}}(\mathfrak{sc})=\mathcal B_0.
\]
For $k\geq2$ we have
$\mathcal B_0=\langle\hat{\omega_1}\htens\hat{\omega_1}^{\,*}\rangle$.

\item\label{part.summary.2} The map $\Phi:\mathcal P\longrightarrow\mathcal G$
is one-to-one and onto precisely in the following cases.
\[
\begin{array}{c|l}
 \g&\text{Conditions}\\ \hline
 A_{r-1}& k\geq2,\ (r,k)\ne(2,2)\\
 C_r& k\geq2,\ \text{or } k=1\text{ and }r\geq3\\
 B_r& k\geq3,\ \text{or } k=2\text{ and }2r+1\text{ is prime}\\
 D_r& k\geq3,\ \text{or } k=2\text{ and }(r=4\text{ or }r
                                            \text{ is an odd prime})
\end{array}
\]
In these cases the inverse of $\Phi$ is given by
$H\longmapsto\langle\hat{\lambda}\mid\phi(\hat{\lambda})\in H\rangle$,
and taking centralizers gives an
order-reversing one-to-one correspondence between the subcategories
of $\mathfrak{sc}$ and the members of $\mathcal P$.

\item\label{part.summary.3} Every modular subcategory of
$\mathcal C_{\widehat{\g},k}$ is generated by a unique subset of
the prime factors given in Section~\ref{sec:affine} and is
equivalent to their Deligne product as a modular tensor category. Its centralizer is generated
by the remaining factors. In
particular, the prime factors, regarded as subcategories of
$\mathcal C_{\widehat{\g},k}$, are unique up to order.
\end{enumerate}
\end{theo}
\begin{proof}
By Section~\ref{sec:affine}, $\Irr\mathfrak{sc}\cong Z(\mathfrak G)$. For each
simple current $\hat{k\omega_i}$ we have
\begin{equation}\label{allphase}
 \beta_{\hat{\lambda},\hat{k\omega_i}}\circ
 \beta_{\hat{k\omega_i},\hat{\lambda}}
 =\exp\big(2\pi\mathrm i\langle\omega_i,\lambda\rangle\big)
          \id_{\hat{k\omega_i}\htens\hat{\lambda}}.
\end{equation}
For $A$ and $C$ this is \eqref{Aphase} and Lemma~\ref{Cbraid},
respectively. For $i=1$ in $B$ and $D$ it follows from
$\langle\omega_1,\lambda\rangle=l_1$ and Lemma~\ref{Bbraid}.
For $i=r-1,r$ in type $D$ each scalar is a character of $P/Q$
by the proof of Lemma~\ref{Dcolor} and $\langle\omega_i,Q\rangle\subseteq\Z$.
They are equal on the generators $\omega_1+Q$ and $\omega_i^*+Q$
by Lemma~\ref{Dweight}, since $\langle\omega_i,\omega_1\rangle=1/2$
and $\langle\omega_i,\omega_i^*\rangle\equiv-r/4\pmod1$.
Thus by \eqref{allphase} and the table in Section~\ref{sec:finite},
$\hat{\lambda}$ centralizes $\mathfrak{sc}$ if and only if $\phi(\hat{\lambda})=0$.

For $k\geq2$, by Lemmas~\ref{A0}, \ref{C0}, \ref{B0} and~\ref{D0}
and the one box rule,
\[
 \mathcal B_0=\langle\hat{v_0}\rangle
 \subseteq\langle\hat{\omega_1}\htens\hat{\omega_1}^{\,*}\rangle
 \subseteq\mathcal B_0,
\]
where the last inclusion follows from Lemma~\ref{color}~(\ref{part.color.1}).

For (\ref{part.summary.2}), the list follows from
Propositions~\ref{Aphi}, \ref{Cprop}, \ref{Bprop}, \ref{Dprop}
and~\ref{level2prop}, Remark~\ref{A12}, Lemma~\ref{CBone} and
Theorem~\ref{one}. In the stated cases $\mathcal B_0\in\mathcal P$.
For $H\in\mathcal G$, $\langle\hat{\lambda}\mid\phi(\hat{\lambda})\in H\rangle$
contains $\mathcal B_0$ and has image $H$ since every color occurs.
By injectivity these are all the members of $\mathcal P$.
Now apply \eqref{correspondence}.

For (\ref{part.summary.3}), identify $\mathcal C=\mathcal C_{\widehat{\g},k}$
with $\mathcal C_1\boxtimes\cdots\boxtimes\mathcal C_s$ as in
Section~\ref{sec:affine}. For $I\subseteq\{1,\ldots,s\}$,
$\mathcal C_I=\langle\mathcal C_i\mid i\in I\rangle$ consists of sums of
$X_1\boxtimes\cdots\boxtimes X_s$ with $X_i\in\Irr\mathcal C_i$ and
$X_i=\zero$ for $i\notin I$. Thus by modularity of the factors,
\[
 \mathcal C_I\cap\mathcal C_J=\mathcal C_{I\cap J},\qquad
 I=\{i\mid\mathcal C_i\subseteq\mathcal C_I\},\qquad
 \operatorname{Cent}_{\mathcal C}(\mathcal C_I)=\mathcal C_{I^c}.
\]
Every pointed modular subcategory is some $\mathcal C_I$.
In type $A$ this follows from the prime powers in
Theorems~\ref{Athm} and~\ref{one}. In the other types it is trivial,
$\mathfrak{sc}$ or, in type $D$, $\langle\hat{k\omega_{r-1}}\rangle$
or $\langle\hat{k\omega_r}\rangle$
(Theorems~\ref{Cthm}, \ref{Bthm}, \ref{Dthm}, \ref{two} and~\ref{one}).
In the cases of (\ref{part.summary.2}), taking centralizers gives
all modular subcategories in $\mathcal P$. Otherwise $\mathcal C$ is
pointed or prime (Remark~\ref{A12} and Theorems~\ref{two} and~\ref{one}).

In any prime decomposition
$\mathcal C\cong\mathcal D_1\boxtimes\cdots\boxtimes\mathcal D_t$,
write $\mathcal D_j=\mathcal C_{I_j}$ as subcategories of $\mathcal C$.
Since the $\mathcal D_j$ generate $\mathcal C$ and intersect pairwise
in $\langle\zero\rangle$, primeness gives
\[
 I_1\sqcup\cdots\sqcup I_t=\{1,\ldots,s\},\quad |I_j|=1
 \quad\Longrightarrow\quad t=s,\quad
 \mathcal D_j=\mathcal C_{\sigma(j)}\text{ for some }\sigma\in S_s.\qedhere
\]
\end{proof}

\begin{coro}\label{nosimple}
Suppose that a nontrivial premodular subcategory $\mathcal B$
of $\mathcal{C}_{\widehat{\mathfrak{g}},k}$ contains no simple current other than $\zero$. Then
$\mathcal B=\mathcal B_0$ and one of the following holds.
\begin{enumerate}
\item\label{part.nosimple.1} $\g=A_{r-1}$, $k\geq2$ and $\gcd(r,k)=1$.

\item\label{part.nosimple.2} $\g=C_r$ and both $r$ and $k$ are odd.

\item\label{part.nosimple.3} $\g=D_r$ and $k\geq3$ is odd.
\end{enumerate}
Conversely, $\mathcal B_0$ has this property in each of
the above cases.
\end{coro}
\begin{proof}
We have $\mathcal B\in\mathcal P$. The proof of Theorem~\ref{two}
excludes level two in types $B$ and $D$, since every member of
$\mathcal P$ then contains $\hat{2\omega_1}$. Thus
$\mathcal B_0\subseteq\mathcal B$ by Section~\ref{sec:affine}.

The kernel of $\phi:\Irr\mathfrak{sc}\to Z(\mathfrak G)$ consists of
the simple currents in $\mathcal B_0$. Since $\phi(\hat{k\omega_i})=k\col(\omega_i)$,
in type $A$ this kernel is trivial precisely when $\gcd(r,k)=1$.
In type $C$ the nontrivial simple current has color $kr\pmod2$.
In type $B$ it has color $0$. In type $D$ the map is bijective
precisely when $k$ is odd. In every case of
trivial kernel the map is onto, so any subcategory containing
$\mathcal B_0$ and a nonzero color contains another simple current
by Lemma~\ref{commonphi}~(\ref{part.commonphi.1}). Excluding the pointed categories at
level one gives exactly (\ref{part.nosimple.1})--(\ref{part.nosimple.3}).
\end{proof}

\begin{coro}
The numbers of proper nontrivial premodular subcategories and
sub-MTCs are as follows, with $d(n)$ and $\omega(n)$ as in
Proposition~\ref{Aprop} and Theorem~\ref{Athm}, respectively.\label{counts}
\[
\begin{tabular}{|c|c|c|c|}
\hline
$\g$&Conditions&Premodular&Modular\\ \hline
$A_{r-1}$&$k=1$&$d(r)-2$&$2^{\omega(r)}-2$\\
&$(r,k)=(2,2)$&1&0\\
&$k\geq2$, $(r,k)\ne(2,2)$&$2(d(r)-1)$&$2(2^{\omega(r)-\omega(\gcd(r,k))}-1)$\\ \hline
$C_r$&$(r,k)=(2,1)$&1&0\\
&$rk$ even, $(r,k)\ne(2,1)$&2&0\\
&$rk$ odd&2&2\\ \hline
$B_r$&$k=1$&1&0\\
&$k=2$&$d(2r+1)$&0\\
&$k\geq3$&2&0\\ \hline
$D_r$, $r$ odd&$k=1$&1&0\\
&$k=2$&$d(2r)$&0\\
&$k\geq3$ even&4&0\\
&$k\geq3$ odd&4&2\\ \hline
$D_r$, $r$ even&$k=1$, $4\mid r$&3&0\\
&$k=1$, $r\equiv2\pmod4$&3&2\\
&$k=2$&$d(2r)+4$&0\\
&$k\geq3$ even&8&0\\
&$k\geq3$ odd, $4\mid r$&8&2\\
&$k\geq3$ odd, $r\equiv2\pmod4$&8&6\\ \hline
\end{tabular}
\]
\end{coro}

\begin{proof}
Theorem~\ref{summary}~(\ref{part.summary.2}) gives $2(|\mathcal G|-1)$ proper
nontrivial premodular subcategories whenever $\Phi$ is bijective.
In the pointed cases we count the proper nontrivial subgroups of
$\Irr\mathfrak{sc}$. The other entries follow from Remark~\ref{A12}, Proposition~\ref{level2prop} and Lemma~\ref{CBone}.
For $t$ prime factors, Theorem~\ref{summary}~(\ref{part.summary.3}) gives $2^t-2$
proper nontrivial sub-MTCs, counted as subcategories.
\end{proof}

By Theorem~\ref{summary}~(\ref{part.summary.1}),
$\hat{\omega_1}\htens\hat{\omega_1}^{\,*}$ generates $\mathcal B_0$
for $k\geq2$. For each simple object $\hat{\mu}$ which is not a
simple current, let
\[
 m_{\hat{\mu}}=\min\{m\in\Z_{>0}\mid
 \hat{\omega_1}\htens\hat{\omega_1}^{\,*}
       <(\hat{\mu}\htens\hat{\mu}^{\,*})^m\},
 \qquad \min\emptyset=\infty.
\]
Denote by $d$ the number of distinct simple summands of
$\hat{\omega_1}\htens\hat{\mu}$.

\begin{theo}\label{boxpower}
Let $k\geq2$ and let $\hat{\mu}$ be a simple object which is not
a simple current.
\begin{enumerate}
\item\label{part.boxpower.1} In type $A_{r-1}$, $m_{\hat{\mu}}=1$.
In types $C_r$, $B_r$ and $D_r$, the multiplicities of the row
and the column of two boxes in $\hat{\mu}\htens\hat{\mu}^{\,*}$
differ by at most one. In type $C_r$ for $k\geq2$ and in types
$B_r$ and $D_r$ for $k\geq3$,
\[
 m_{\hat{\mu}}=
 \begin{cases}
  1,& d\geq3,\\
  2,& d=2.
 \end{cases}
\]

\item\label{part.boxpower.2} In types $B_r$ and $D_r$ at level two let
$n=2r+1$ and $n=r$, respectively. Then
\[
 m_{\hat{\mu}}=
 \begin{cases}
  2,\quad\text{if the diagram of $\mu$ has a half column},\\
  \min\{t\in\Z_{>0}\mid tj\equiv\pm1\pmod n\},
       \quad\text{if $\mu=[1^j]$}.
 \end{cases}
\]

\item\label{part.boxpower.3} The least exponent common to all
such $\hat{\mu}$ is given by
\[
\begin{array}{c|l|c}
 \g & \text{Conditions} & \max_{\hat{\mu}}m_{\hat{\mu}}\\ \hline
 A_{r-1} & k\geq2 & 1\\
 C_r & k\geq2 & 2\\
 B_r,\ D_r & k\geq3 & 2\\
 B_r & k=2,\ 2r+1\text{ prime} & r\\
 D_r & k=2,\ r\text{ an odd prime} & (r-1)/2
\end{array}
\]
In the remaining cases no such integer exists.
\end{enumerate}
\end{theo}
\begin{proof}
In type $A$ the assertion follows from \eqref{AV} and the proof
of Lemma~\ref{Aadj}. Consider types $C$, $B$ and $D$. Let $s$ be
the number of nonzero affine Dynkin labels $\mu_0,\mu_1,\ldots,\mu_r$,
where $\mu=\sum_{i=1}^r\mu_i\omega_i$ and
$\mu_0=k-\langle\mu,\theta\rangle$. By Lemmas~\ref{Cbox},
\ref{onebox} and~\ref{sc} and by \eqref{hom},
\[
 2\leq d=(\hat{\omega_1}\hat{\mu},\hat{\omega_1}\hat{\mu})
   =(\hat{\omega_1}^{\,2},\hat{\mu}\hat{\mu}^*).
\]
The three summands of $\hat{\omega_1}^{\,2}$ are the unit object,
the row and the column of two boxes. The adjoint module $\hat{v_0}$
corresponds to the row in type $C$ and to the column in types
$B$ and $D$. Recall that $[1^2]=2\omega_2$ in type $B_2$.
By Urichuk and Walton
\cite[(\sourceref{UW}{17})]{UW},
\[
 (\hat{v_0},\hat{\mu}\hat{\mu}^*)=
 N_{\hat{v_0},\hat{\mu}}^{\hat{\mu}}=s-1.
\]
Since $(\zero,\hat{\mu}\hat{\mu}^*)=1$, the other two-box diagram
has multiplicity $d-s$.

We claim that
\[
                         2s-2\leq d\leq2s.
\]
Indeed, each $\mu_i>0$ gives
a deletion in row $i$ and an addition in row $i+1$ for
\[
 C_r:\ 1\leq i<r,\qquad
 B_r:\ 2\leq i<r,\qquad
 D_r:\ 2\leq i\leq r-2.
\]
In type $C$ the two end labels $\mu_0,\mu_r$, when positive,
give an addition in the first row and a deletion in the last row,
respectively.

In types $B$ and $D$, we may add a box to the first row if
$\mu_0>0$ and delete one from it if $\mu_1>0$. If both are
positive, we may also add a box to the second row. In type $B$
we retain the diagram if $\mu_r>0$ and may delete a box from
the last row if $\mu_r\geq2$. In type $D$, $\mu_{r-1}>0$ and
$\mu_r>0$ allow us to increase and decrease the signed length
of row $r$, respectively. If both are positive, we may also
delete a box from row $r-1$. Thus at each end we count either
twice the number of positive labels or one less, as claimed.

It follows that $|(s-1)-(d-s)|\leq1$. The two multiplicities sum
to $d-1$, so both are positive if and only if $d\geq3$. If $d=2$,
just one of the two diagrams occurs. For $k\geq2$ in type $C$
and $k\geq3$ in types $B$ and $D$, its square contains the other
by the proofs of Lemmas~\ref{Ctwo} and~\ref{twobox}. Since
$\zero<\hat{\mu}\hat{\mu}^*$, this proves (\ref{part.boxpower.1}).

For (\ref{part.boxpower.2}), a diagram with a half column has at most
one full box. Thus $d=2$ by Lemma~\ref{onebox}. By the proof of
Lemma~\ref{half}, $\hat{v_0}<\hat{\mu}\hat{\mu}^*$, so
$\hat{2\omega_1}$ does not occur. Since
$\hat{2\omega_1}<\hat{v_0}^{\,2}$ by \eqref{vv2}, we get $m_{\hat{\mu}}=2$.

Otherwise $\mu=[1^j]$ with $1\leq j<N/2$, where $N=2r+1$ in
type $B$ and $N=2r$ in type $D$. As in Section~\ref{sec:BDtwo},
we read heights modulo $N$ up to sign. By Lemma~\ref{column}, multiplication by $\hat{\mu}$ adds
or subtracts $j$. Since $\hat{\mu}$ is self-dual, the heights in
$(\hat{\mu}\htens\hat{\mu}^{\,*})^m=\hat{\mu}^{\,2m}$ are precisely
\[
                    0,\ 2j,\ 4j,\ \ldots,\ 2mj.
\]
At height $0$ we have $\zero\oplus\hat{2\omega_1}$. By
\eqref{oneboxsquare} we need only obtain height $2$, i.e.,
\[
 2tj\equiv\pm2\pmod N\quad\Longleftrightarrow\quad
 tj\equiv\pm1\pmod n
\]
for some $1\leq t\leq m$. This proves (\ref{part.boxpower.2}). In particular,
$m_{\hat{\mu}}<\infty$ if and only if $\gcd(j,n)=1$. In this case
$m_{\hat{\mu}}=\min\{u,n-u\}$, where $1\leq u<n$ and $uj\equiv1\pmod n$.

For (\ref{part.boxpower.3}), since $\zero<\hat{\mu}\hat{\mu}^*$,
every summand of $(\hat{\mu}\hat{\mu}^*)^m$ also occurs in
$(\hat{\mu}\hat{\mu}^*)^{m+1}$. Thus the least common exponent is
$\max_{\hat{\mu}}m_{\hat{\mu}}$ whenever finite.
In the cases of (\ref{part.boxpower.1}) with bound two, equality
holds for $\mu=\omega_r$ by Lemmas~\ref{Cbox} and~\ref{onebox}.
In (\ref{part.boxpower.2}), if $n$ is composite, its least prime
divisor is an admissible height $j$ for which the congruence has
no solution. If $n$ is prime, $\min\{u,n-u\}\leq(n-1)/2$.
For $j=2$ we have $u=(n+1)/2$, so equality holds.
Since $n\geq5$ in this case, the bound also covers the diagrams
with a half column.
\end{proof}

For example, in type $B_r$ at level two, $v_0=[1^2]$ and the
least $t>0$ with $2t\equiv\pm1\pmod{2r+1}$ is $r$. Thus
\[
 \langle\hat{\omega_1}^{\,2}\rangle
 =\langle\hat{v_0}^{\,2}\rangle=\mathcal B_0,\qquad
 m_{\hat{\omega_1}}=1,\qquad m_{\hat{v_0}}=r.
\]
Here the equality of subcategories follows from \eqref{neutral} and
$\hat{\omega_1}^{\,2}<(\hat{v_0}^{\,2})^r$.

In type $D_4$ at level two, $\Phi$ is bijective by
Proposition~\ref{level2prop}~(\ref{part.level2prop.3}). Nevertheless,
by \eqref{vv2},
\[
 \hat{\omega_2}^{\,2}
 =\zero\oplus\hat{2\omega_1}\oplus\hat{2\omega_3}\oplus\hat{2\omega_4}.
\]
All four summands are simple currents. Thus no power of
$\hat{\omega_2}^{\,2}$ contains $\hat{\omega_2}$, although
$\langle\hat{\omega_2}\rangle=\mathcal B_0$.

\section*{Acknowledgement}

 Y. Xiao presented the results for types $A$ and $C$ in an invited
talk at the International Conference on Vertex Algebra, Category
Theory and Related Topics, held at the Chern Institute of Mathematics,
Nankai University, Tianjin, in July 2026. The authors thank Professors Chongying Dong and Feng Xu for helpful discussion. And they thank Professor Terry Gannon for bringing Sawin's work \cite{Sa2} to their attention. The authors used ChatGPT to discuss the proofs for types $B$ and $D$. They take full responsibility for the correctness of all mathematical
results in this paper.


\begin{thebibliography}{99}

\bibitem{BKW}
G. Black, R. King, B. Wybourne, Kronecker products for compact
semisimple Lie groups, \textit{J. Phys. A} \textbf{16} (1983), 1555--1589.

\bibitem{Br}
T. Branson, Spectra of self-gradients on spheres,
{\textit{J. Lie Theory}}
\textbf{9} (1999), 491--506.

\bibitem{BD}
T. Bröcker, T. tom Dieck, \textit{Representations of Compact Lie Groups}, Graduate Texts in Mathematics, vol. 98, Springer, New York, NY, 1985.

\bibitem{Cu}
C. Cummins, $\mathfrak{su}(n)$ and $\mathfrak{sp}(2n)$ WZW fusion rules,
\textit{J. Phys. A} \textbf{24} (1991), 391--400.

\bibitem{CK}
C. Cummins, R. King, WZW fusion rules for the classical Lie algebras,
\textit{Canad. J. Phys.} \textbf{72} (1994), 342--344.

\bibitem{DMS}
P. Di Francesco, P. Mathieu, D. S\'en\'echal, \textit{Conformal Field
Theory}, Graduate Texts in Contemporary Physics, Springer-Verlag,
New York, NY, 1997.

\bibitem{EGNO}
P. Etingof, S. Gelaki, D. Nikshych, V. Ostrik,
\textit{Tensor Categories}, Mathematical Surveys and Monographs,
vol. 205, American Mathematical Society, Providence, RI, 2015.

\bibitem{FTXZ}
Q. Fang, Y. Teng, Y. Xiao, W. Zheng, Sub-structure in module category
of Virasoro vertex operator algebras $L(c_{p,q},0)$, {\textit{Algebra Colloq.}}  \textbf{33} (2026), 639--654.

\bibitem{FHL}
I. Frenkel, Y. Huang, J. Lepowsky, On axiomatic approaches to vertex
operator algebras and modules, \textit{Mem. Amer. Math. Soc.}
\textbf{104} (1993), no.~494, vii+64 pp.

\bibitem{FLM}
I. Frenkel, J. Lepowsky, A. Meurman,
\textit{Vertex Operator Algebras and the Monster}, Pure Appl.
Math., vol. 134, Academic Press, Boston, 1988.

\bibitem{FrenkelZhu1992}
I. Frenkel, Y. Zhu, Vertex operator algebras associated to representations
of affine and Virasoro algebras, \textit{Duke Math. J.} \textbf{66} (1992), 123--168.

\bibitem{Gan}
T. Gannon, The automorphisms of affine fusion rings,
\textit{Adv. Math.} \textbf{165} (2002), 165--193.

\bibitem{H1}
Y. Huang, Vertex operator algebras and the Verlinde conjecture,
\textit{Commun. Contemp. Math.} \textbf{10} (2008), 103--154.

\bibitem{H2}
Y. Huang, Rigidity and modularity of vertex tensor categories,
\textit{Commun. Contemp. Math.} \textbf{10} (2008), 871--911.

\bibitem{HK}
Y. Huang, A. Kirillov, J. Lepowsky, Braided tensor categories and
extensions of vertex operator algebras, \textit{Comm. Math. Phys.}
\textbf{337} (2015), 1143--1159.

\bibitem{HL}
Y. Huang, J. Lepowsky, Intertwining operator algebras and vertex tensor
categories for affine Lie algebras, \textit{Duke Math. J.} \textbf{99} (1999), 113--134.

\bibitem{LL1}
J. Lepowsky, H. Li, \textit{Introduction to Vertex Operator Algebras
and Their Representations}, Progr. Math., vol. 227, Birkh\"auser,
Boston, MA, 2004.

\bibitem{Li}
H. Li, Extension of vertex operator algebras by a self-dual simple
module, \textit{J. Algebra} \textbf{187} (1997), 236--267.

\bibitem{LiAff}
H. Li, Certain extensions of vertex operator algebras of affine type,
\textit{Comm. Math. Phys.}
\textbf{217} (2001), 653--696.

\bibitem{Mu}
M. M\"uger, On the structure of modular categories,
\textit{Proc. Lond. Math. Soc.} \textbf{87} (2003), 291--308.

\bibitem{Ok}
S. Okada, Pieri rules for classical groups and equinumeration between
generalized oscillating tableaux and semistandard tableaux,
\textit{Electron. J. Combin.} \textbf{23} (2016), 27 pp.

\bibitem{Sa2}
S. Sawin, Closed subsets of the Weyl alcove and TQFTs,
\textit{Pacific J. Math.} \textbf{228} (2006), 305--324.

\bibitem{UW}
A. Urichuk, M. Walton, Adjoint affine fusion and tadpoles,
\textit{J. Math. Phys.} \textbf{57} (2016), 061702.

\bibitem{Xu1}
F. Xu, On representing some lattices as lattices of intermediate
subfactors of finite index, \textit{Adv. Math.} \textbf{220} (2009), 1317--1356.

\end{thebibliography}
\end{document}